\documentclass[a4paper,12pt]{article}
\usepackage{mathrsfs}
\usepackage{mathdots}
\usepackage{amsthm}
\usepackage{amsmath,amssymb}                                        
\usepackage{tikz}
\usepackage{caption}    
\usepackage{subcaption} 
\usetikzlibrary{positioning}

\usetikzlibrary{arrows.meta, decorations.markings}
\usepackage{enumitem}
\usepackage{bbm}
\usepackage{fancyhdr,graphicx}
\usepackage{amsfonts}
\usepackage{amssymb}
\usepackage{latexsym,bm}
\usepackage{newlfont}
\usepackage{latexsym}

\usepackage[numbers,sort&compress]{natbib}
\usepackage{multirow}
\usepackage[pagewise]{lineno}
\usepackage{booktabs}
\usepackage{float}
\usepackage{array}
\usepackage{tabularx}
\usepackage[top=2.5cm,bottom=2.5cm,left=2.5cm,right=2.5cm]{geometry}

\newcommand{\ind}[1]{\mathbf{1}\left[#1\right]}
\newtheorem{thm}{Theorem}[section]
\newtheorem{Lemma}{Lemma}[section]
\newtheorem{Theorem}[thm]{Theorem}
\newtheorem{cor}{Corollary}[section]

\newtheorem{defn}{Definition}[section]
\newtheorem{claim}{Claim}

\newtheorem{observation}{Observation}[section] 

\makeatletter
\long\def\@makecaption#1#2{%
 \vskip\abovecaptionskip
  \sbox\@tempboxa{{#1.}\quad #2}%
 \ifdim \wd\@tempboxa >\hsize
    { #1.}\quad #2\par
     \else
  \global \@minipagefalse
   \hb@xt@\hsize{\hfil\box\@tempboxa\hfil}%
   \fi
   \vskip\belowcaptionskip}
\makeatother

\usepackage{latexsym,bm}
\usepackage{adjustbox}
\usepackage{etoolbox}
\BeforeBeginEnvironment{tikzpicture}{\begin{adjustbox}{max width=\linewidth}}
\AfterEndEnvironment{tikzpicture}{\end{adjustbox}}
\usepackage[hidelinks]{hyperref}
\graphicspath{{./}}

\title{The maximum size of 1-planar graphs with bounded degree and matching number}

\author{ Sai Chen, Wei Li\thanks{ Corresponding author.
 E-mail address: liw@nwpu.edu.cn.}\\
\small{School of Mathematics and Statistics,}\\
 \small{Northwestern Polytechnical University,
 Xi'an, Shaanxi, 710129, P. R. China.}\\
}

\date{}

\begin{document}
\maketitle

\begin{abstract}
Chv\'{a}tal and  Hanson in 1976 investigated the maximum size of all finite graphs with maximum degree $\Delta(G)<d$ and matching number $\nu(G)<s$. Following this work, Jaffke and Lima gave the maximum size of planar graphs with $\Delta(G)<d$ and  $\nu(G)<s$ in 2023. The 1-planar graphs are a natural generalization of planar graphs. In this paper, we determine the maximum number of edges of  1-planar graphs with bounded maximum degree and bounded matching number, which generalize the result of planar graphs. Moreover, we show that  the bound in our result is tight.
\end{abstract}



\section{Introduction}

Throughout this paper, all graphs are finite, undirected, and simple.
Let $G$ be a graph with vertex set $V(G)$ and edge set $E(G)$. The number of vertices of $G$, denoted by $n(G)$, is the \textit{order} of $G$. The number of edges in $G$, denoted by $e(G)$, is the \textit{size} of $G$.
For a vertex \(v\in V(G)\), let \(N_G(v)\) denote the set of vertices adjacent to \(v\). The degree of $v$ in $G$ is denoted by $d_G(v)$. When there is no ambiguity of $G$, we simply write \(N(v)\) and \(d(v)\). Let \(\Delta(G)\) denote the maximum degree of \(G\). A proper vertex coloring of \(G\) is an assignment of colors to the vertices of \(G\) such that any two adjacent vertices receive distinct colors. The \emph{chromatic number} of \(G\), denoted by \(\chi(G)\), is the minimum number of colors needed for a proper vertex coloring of \(G\). The \emph{clique number} of a graph G is the maximum number of vertices in a complete subgraph of it.
A \emph{matching} in a graph \(G\) is a set of pairwise non-adjacent edges. A \emph{perfect matching} of a graph is
a matching covering all the vertices. The \emph{matching number} of \(G\), denoted by \(\nu(G)\), is the maximum cardinality of a matching in \(G\). For a vertex \(v\in V(G)\), we denote by \(G-v\) the graph obtained from \(G\) by deleting \(v\) together with all the edges incident with \(v\). A graph \(G\) is called \emph{factor-critical} if, for every vertex \(v\in V(G)\), the graph \(G-v\) has a perfect matching.

 In extremal graph theory, an important series of problems is investigating the maximum size of graphs under a given set of constraints.
 Tur\'{a}n Theorem~\cite{Turan} is one of such fundamental results. It states that among \(n\)-vertex graphs without a clique of size \(r\), the complete \((r-1)\)-partite graph with (almost) equal parts has the maximum number of edges. In 1959, Erd\H{o}s and Gallai~\cite{1959erdos} determined the maximum size of graphs with given matching number.  Recently, the problem of determining the maximum size of graphs with given matching number and forbidding a subgraph has been widely studied. In 2024, Alon and Frankl~\cite{Alon} investigated the maximum size of graphs with matching number at most $s$ and clique number at most $k$. Following this work, in 2024, Gerbner~\cite{Gerbner} studied the maximum size of graphs with bounded matching number and forbidding a graph $F$ ($\chi(F) \geq 3$) or a path. In 2025, Luo et al.~\cite{Lu} investigated the maximum size of graphs with given matching number and forbidding complete bipartite graphs.
 The problem  asks for the maximum size of a graph with $\Delta(G)<d$ and $\nu(G)<s$ can date back to 1960 \cite{Erdos},
 which is a special case of a more general problem posed by Erd\H{o}s and Rado, but they only gave an upper bound for the case $d=s$,
 and the bound is not tight. The tight upper bound for this problem was first obtained by Chv\'{a}tal and Hanson~\cite{chvatal-hanson}  in 1976.
 In 2009, Balachandran and Khare~\cite{balachandran-khare} gave a more structural proof of Chv\'{a}tal and Hanson's results, and they also exhibited some extremal graphs.

 The following theorem gives the maximum size of graphs with $\Delta(G) < d$ and $\nu(G) < s$.
 Before introducing this result, we give some notations. A \textit{tree} is a connected acyclic graph.
 A \textit{star} is a tree with at most one vertex that is not a leaf, and for a positive integer $t$, a \textit{$t$-star}, denoted by $K_{1,t}$, is a star with $t$ leaves.
Given two graphs $G$ and $H$,
the \emph{disjoint union} of $G$ and $H$, denoted by $G+H$,
is the graph with vertex set $V(G) \cup V(H)$ and edge set
$E(G) \cup E(H)$. We denote by $pH$ the graph that is the
disjoint union of $p$ copies of a graph $H$.

 \begin{Theorem}\cite{balachandran-khare}\label{thm2.2}
 	The maximum size of a graph with $\Delta (G) < d$ and $\nu(G)<s$ is
 	$(d-1)(s-1)+\lfloor(d-1)/2\rfloor
 	\left\lfloor
 	\frac{s-1}{\lceil(d-1)/2\rceil}
 	\right\rfloor$.
 	Moreover, a graph achieving this bound is
 	\begin{align}
 	\begin{cases}
 		rK_{1,d-1}+qK'_d, & \text{if } d \text{ is even},\\[1mm]
 		rK_{1,d-1}+qK_d, & \text{if } d \text{ is odd},
 	\end{cases}
 	\label{(1)}
 	\end{align}
 	where
 	$
 	s-1=q\left\lceil\frac{d-1}{2}\right\rceil+r,
 	$
 	with \(r\ge 0\), and \(K'_d\) is obtained from \(K_d\) by deleting the edges of a perfect matching and adding a new vertex adjacent to \(d-1\) vertices.
 \end{Theorem}

  Following these works,
  the maximum size of graphs with given maximum degree and matching number has been investigated under various additional structural restrictions.
  For instance, claw-free graphs were studied by Dibek et al.~\cite{dibek-ekim-heggernes},
  bipartite graphs and split graphs were investigated~\cite{maland} and chordal graphs were considered by Blair et al.~\cite{blair-heggernes-lima-lokshtanov}.
  In 2026, Yang et al.~\cite{Yang} determined the maximum size of connected graphs with given maximum degree and matching number and
  they also showed that the bound in their result is tight.
  In 2023, Jaffke and Lima~\cite{Jaffke-Lima} investigated the maximum size of planar graphs with bounded maximum degree and matching number.

   \begin{thm}\cite{Jaffke-Lima}
   	Let $d, s \geq 2$ be two integers. If $G$ is a planar graph with $\Delta(G)<d$ and $\nu(G)<s$, then
   	\[
    \resizebox{\linewidth}{!}{$\displaystyle
   	e(G) \leq
   	\begin{cases}
   		(d - 1)(s - 1), & \text{if } d = 2 \text{ or } d \geq 7, \\
   		d(s - 1), & \text{if } d = 3, \\
   		(d - 1)(s - 1) + \left\lfloor \frac{s - 1}{2} \right\rfloor, & \text{if } d \in \{4, 5\}, \\
   		(d - 1)(s - 1) + 2 \cdot \left\lfloor \frac{s - 1}{7} \right\rfloor + \ind{(s - 1) \bmod 7 \geq 4}, & \text{if } d = 6,
   	\end{cases}
   	    $}
\]
   	where $\ind{\psi}$ equals $1$ if $\psi$ is true and $0$ otherwise. In all of the above cases, the bounds are tight.
   \end{thm}

A graph G is \emph{\(1\)-planar} if it admits a \emph{drawing} in which each edge is crossed by at most one other edge.
An edge in a \(1\)-planar graph is called a \emph{crossing edge} if it crosses with another edge, and a \emph{non-crossing edge} otherwise.
The 1-planar graphs are a natural generalization of planar graphs and are the most widely studied beyond-planar graphs.
Compared with planar graphs, \(1\)-planar graphs allow higher edge density and involve more complex local structures
induced by crossing edges.

In this paper, as a generalization of planar graphs, we consider the maximum size of 1-planar graphs with bounded maximum degree and matching number. Let \(d\) and \(s\) be two positive integers. We denote by \(\mathcal{M}_1(d,s)\) the family of 1-planar graphs satisfying \(\Delta(G)<d\) and \(\nu(G)<s\).  Our main result is stated as follows.

\begin{Theorem}\label{thm1}
Let $d, s\ge 2$ be two integers. If $G$ is a graph in $\mathcal{M}_1(d, s)$, then
{\small
	\[
	e(G)\le
	\begin{cases}
		(d-1)(s-1),
		& \text{ if } d=2 \text{ or } d\ge 9, \\[3pt]
		
		d(s-1),
		&  \text{ if }d=3, \\[3pt]
		
		(d-1)(s-1)+\left\lfloor\frac{s-1}{2}\right\rfloor,
		&  \text{ if }d=4, \\[5pt]
		
		(d-1)(s-1)+2\left\lfloor\frac{s-1}{2}\right\rfloor,
		&  \text{ if }d=5, \\[5pt]
		
		(d-1)(s-1)+2\left\lfloor\frac{s-1}{3}\right\rfloor,
		&  \text{ if }d=6, \\[5pt]
		
		(d-1)(s-1)+3\left\lfloor\frac{s-1}{5}\right\rfloor
		+\psi(\alpha)
		+2\phi(\alpha),
		&  \text{ if }d=7, \\[5pt]
		
		(d-1)(s-1)+3\left\lfloor\frac{s-1}{13}\right\rfloor
		+\eta(\beta)
		+2\theta(\beta),
		&  \text{ if }d=8 ,
	\end{cases}
	\]
}
where
$
\alpha=(s-1)\bmod 5, \beta=(s-1)\bmod 13,
$
and
\[
\psi(\alpha)=
\begin{cases}
	1, & \text{if } \alpha=3,\\
	0, & \text{otherwise},
\end{cases}
\qquad
\phi(\alpha)=
\begin{cases}
	1, & \text{if } \alpha=4,\\
	0, & \text{otherwise},
\end{cases}
\]
and
\[
\eta(\beta)=
\begin{cases}
	1, & \text{if } 7\leq\beta\leq9,\\
	0, & \text{otherwise},
\end{cases}
\qquad
\theta(\beta)=
\begin{cases}
	1, & \text{if } 10\leq\beta\leq12,\\
	0, & \text{otherwise}.
\end{cases}
\]

	\noindent Moreover, the bounds are tight for all the cases  above.
\end{Theorem}

For each of the above cases of Theorem~\ref{thm1}, we construct concrete graphs that achieve the upper bounds, respectively.
This paper is organized as follows. In Section~\ref{pre}, we define the necessary concepts and state preliminary results
that will be used throughout the proof. In Section~\ref{proof}, we prove the main result Theorem~\ref{thm1}.



\section{Preliminaries}\label{pre}

In this section, we will introduce some concepts and known results related to 1-planar graphs, which will be used in the
proof of our main result.


 A \(1\)-planar graph is called \emph{maximal} if no edge can be added while preserving both simplicity and \(1\)-planarity. It is well known that every \(1\)-planar graph with \(n\ge 3\) vertices has at most \(4n-8\) edges~\cite{Hong-Tok}. A \(1\)-planar graph attaining this bound is called an \emph{optimal \(1\)-planar graph}.

\begin{thm}\cite{Hong-Tok}\label{lemma2.1}
	If \(G\) is a \(1\)-planar graph on \(n\ge 3\) vertices, then \(e(G)\le 4n-8\).
\end{thm}

A graph $G$ is said to be \emph{planar} if it can be embedded in the plane without any crossing.
A planar drawing of $G$ is called a \emph{plane graph}.
  A \emph{quadrangulation} of the plane is a simple plane graph in which every face is bounded by a cycle of length four. The following theorem shows that a quadrangulation can be obtained by deleting all crossing edges in optimal 1-planar graphs.

\begin{thm}\cite{S10}\label{lemma2.2}
	Let \(G\) be an optimal \(1\)-planar graph. If all crossing edges are removed from \(G\), then the resulting graph is a \(3\)-connected quadrangulation of the plane.
\end{thm}

Any optimal 1-planar graph can be obtained by adding a pair of crossing edges within each face of a \(3\)-connected quadrangulation.
Then the parity of vertex degree in optimal \(1\)-planar graphs follows immediately.

\begin{cor}\label{corollary2.1}
	Let \(G\) be an optimal \(1\)-planar graph. Then every vertex of \(G\) has even degree.
\end{cor}

For a plane graph $G$, the \emph{degree of a face} is the number of edges on its boundary. A face of degree \(i\) is called an \emph{\(i\)-face}. We denote by \(f(G)\) the number of faces of \(G\).
A maximal \(1\)-planar graph admits a useful structural characterization concerning the degree of faces.

\begin{thm}\cite{Hong-Tok}\label{lemma2.3}
	Let \(G\) be a maximal \(1\)-planar graph. If all crossing edges are removed from \(G\), then every face of the resulting plane graph has degree \(3\) or \(4\).
\end{thm}

An \emph{edge coloring} of a graph is an assignment of colors to its edges such that any two edges that share a common endvertex receive distinct colors.
By Vizing's Theorem, every graph \(G\) admits an edge coloring using at most \(\Delta(G)+1\) colors. Thus, \(E(G)\) can be partitioned into at most \(\Delta(G)+1\) matchings.
The following
useful observation follows directly from the above discussion.

\begin{observation}\label{abser2.1}
	Let $G$ be a 1-planar graph with $\Delta(G)<d$ and $\nu(G)<s$.
	If $G$ is \(\Delta(G)\)-edge-colorable, then $G$ has at most \((d-1)(s-1)\) edges.
\end{observation}

The following theorem gives an edge-coloring property for \(1\)-planar graphs.

\begin{thm}\cite{Zhang-Wu}\label{lemma2.5}
	Every \(1\)-planar graph with maximum degree at least \(10\) is \(\Delta(G)\)-edge-colorable.
\end{thm}



\section{Proof of Theorem 1.3}\label{proof}

In this section, we will  prove the main result by discussing different values of $d$, which is the upper bound of the maximum degree.

A graph in \(\mathcal{M}_1(d,s)\) with the maximum number of edges is called \emph{edge-extremal}.
Before we proceed with the proof, we  introduce an important lemma which  will be central in our proof. It allows us to assume an extra
structural property when we consider connected components of edge-extremal graphs.

\begin{Lemma}\cite{balachandran-khare}\label{lemma2.4}
	Let \(G\) be an edge-extremal graph in \(\mathcal{M}_1(d, s)\) with the maximum number of connected components that are \((d-1)\)-stars. Then every connected component of \(G\) that is not a \((d-1)\)-star is factor-critical.
\end{Lemma}

We first observe that, when \(d\le 6\), the graphs achieving the upper bound of formula~(\ref{(1)}) in   Theorem~\ref{thm2.2} are 1-planar. We naturally obtain the following consequence, and all these upper bounds are tight.

\begin{Lemma}\label{lem3.2}
Let  $G$ be a graph in $\mathcal{M}_{\mathrm{1}}(d, s)$ with $d\le 6$. Then
\[
e(G)\le
\begin{cases}
s-1, & \text{if } d=2,\\
3(s-1), & \text{if } d=3,\\
7\left\lfloor\frac{s-1}{2}\right\rfloor+3((s-1)\bmod 2), & \text{if } d=4,\\
10\left\lfloor\frac{s-1}{2}\right\rfloor+4((s-1)\bmod 2), & \text{if } d=5,\\
17\left\lfloor\frac{s-1}{3}\right\rfloor+5((s-1)\bmod 3), & \text{if } d=6.\\
\end{cases}
\]
\end{Lemma}

The result below follows from Theorem~\ref{lemma2.5} and Observation~\ref{abser2.1}.

\begin{Lemma}\label{lem3.3}
 Let $G$ be a graph in $\mathcal{M}_{\mathrm{1}}(d,s)$ with $d\ge 11$. Then $e(G)\le (d-1)(s-1)$.
 Moreover, equality holds if $G$ is isomorphic to $(s-1)K_{1,d-1}$.
\end{Lemma}

\begin{proof}
	If $\Delta(G)=d-1$, then $d-1\geq 10$. By Theorem~\ref{lemma2.5}, we have $e(G)\le \Delta(G) (s-1)=(d-1)(s-1)$.
		If $\Delta(G)< d-1$, by Vizing's theorem, we have $e(G)\le (\Delta(G)+1) (s-1)\le(d-1)(s-1)$, which completes the proof.
\end{proof}

It remains to consider the case when $d\in\{7, 8, 9, 10\}$. Firstly, we consider the case that \(d\in\{9,10\}\).

\begin{Lemma}\label{lem3.4}
	For a graph \(G\in \mathcal{M}_\mathrm{1}(d, s)\) with \(d\in\{9,10\}\), it holds that \(e(G)\le (d-1)(s-1)\).
   Moreover, equality holds when \(G\) is isomorphic to \( (s-1)K_{1,d-1}\).
\end{Lemma}

\begin{proof}
	For \(d\in\{9,10\}\), let \(G\) be an edge-extremal graph in \(\mathcal{M}_1(d,s)\) with the maximum number of connected components which are stars. We claim that every connected component of \(G\) is isomorphic to \(K_{1,d-1}\).
	Let $H$ be a connected component of $G$.
	Suppose, to the contrary,  \(H\) is not isomorphic
	to \(K_{1,d-1}\). If \(H\) is a star, then \(H\) is isomorphic
	to \(K_{1,a}\) for some \(a\le d-2\). Replacing \(H\) with a copy of \(K_{1,d-1}\) produces a graph in \(\mathcal{M}_1(d,s)\) with more edges than \(G\), contradicting the edge-extremality of \(G\). Hence \(H\) is not a star.
		Let \(\nu_1\) denote the size of a maximum matching in \(H\). By Lemma~\ref{lemma2.4}, the component \(H\) other than star is factor-critical, and hence \(n(H)=2\nu_1+1\). Since \(H\) is \(1\)-planar, Theorem~\ref{lemma2.1} implies that \(e(H)\le 4n(H)-8=8\nu_1-4\).
	Replacing \(H\) with a copy of \(\nu_1K_{1,d-1}\). The resulting graph still belongs to
	\(\mathcal{M}_1(d,s)\). Moreover, since \(d\in\{9,10\}\), we have \(d-1\ge 8\), and therefore $e(\nu_1K_{1,d-1})=\nu_1(d-1)\ge 8\nu_1>e(H)$. Hence the resulting graph has strictly more edges than \(G\), a contradiction.
	Therefore every connected component of \(G\) is isomorphic to \(K_{1,d-1}\). Consequently, \(e(G)\le (d-1)(s-1)\).
\end{proof}

\begin{figure}[ht]
	\begin{subfigure}[b]{0.45\textwidth}
		\centering 
		\begin{tikzpicture}
		[
		scale=0.85,
		vertex/.style={
			circle,
			draw=black,
			fill=black,
			inner sep=1.4pt,
			line width=0.8pt
		},
		edge/.style={
			draw=black,
			line width=0.9pt
		}
		]
		\node[vertex] (A) at (0,0) {};
		\node[vertex] (B) at (-0.4,3.5) {};
		\node[vertex] (C) at (0.4,3.5) {};
		\node[vertex] (D) at (-1.2,3.5) {};
		\node[vertex] (E) at (1.2,3.5) {};
		\node[vertex] (F) at (-2,3.5) {};
		\node[vertex] (G) at (2,3.5) {};
		
		\draw[edge] (A) -- (B);
		\draw[edge] (A) -- (C);
		\draw[edge] (A) -- (D);
		\draw[edge] (A) -- (E);
		\draw[edge] (A) -- (F);
		\draw[edge] (A) -- (G);
		\end{tikzpicture}
		\caption{$K_{1,6}$}
	\end{subfigure}
	\hfill 
	\begin{subfigure}[b]{0.45\textwidth}
		\centering 
		\begin{tikzpicture}[
			scale=0.7,
		vertex/.style={
			circle,
			draw=black,
			fill=black,
			inner sep=1.4pt,
			line width=0.8pt
		},
		edge/.style={
			draw=black,
			line width=0.9pt
		}
		]
		
		\node[vertex] (A) at (0,0) {};
		\node[vertex] (B) at (6,0) {};
		\node[vertex] (C) at (3,4.5) {};
		
		\node[vertex] (D) at (2,1) {};
		\node[vertex] (E) at (4,1) {};
		\node[vertex] (F) at (2.6,2) {};
		\node[vertex] (G) at (3.4,2) {};
		
		\draw[edge] (A) -- (B);
		\draw[edge] (A) -- (C);
		\draw[edge] (B) -- (C);
		
		\draw[edge] (D) -- (E);
		\draw[edge] (E) -- (G);
		\draw[edge] (F) -- (G);
		\draw[edge] (F) -- (D);
		
		\draw[edge] (A) -- (D);
		\draw[edge] (E) -- (B);
		\draw[edge] (C) -- (F);
		\draw[edge] (C) -- (G);
		
		\draw[edge,red] (A) -- (E);
		\draw[edge,red] (D) -- (B);
		
		\draw[edge,red] (D) -- (G);
		\draw[edge,red] (E) -- (F);
		
		\draw[edge,red] (D) -- (C);
		\draw[edge,red] (A) -- (F);
		
		\draw[edge,red] (B) -- (G);
		\draw[edge,red] (E) -- (C);
		\end{tikzpicture}
		\caption{$A_3$}
	\end{subfigure}
		\begin{subfigure}[b]{0.44\textwidth}
		\centering 
		\resizebox{\linewidth}{!}{%
\begin{tikzpicture}
			[
			scale=0.6,
			vertex/.style={
				circle,
				draw=black,
				fill=black,
				inner sep=1.4pt,
				line width=0.8pt
			},
			edge/.style={
				draw=black,
				line width=0.9pt
			}
			]
			\node[vertex] (A) at (0,0) {};
			\node[vertex] (B) at (5,0) {};
			\node[vertex] (C) at (0,5) {};
			\node[vertex] (D) at (5,5) {};
			
			\node[vertex] (E) at (1.5,1.5) {};
			\node[vertex] (F) at (3.5,1.5) {};
			\node[vertex] (G) at (1.5,3.5) {};
			\node[vertex] (H) at (3.5,3.5) {};
			
			\node[vertex] (I) at (2.5,2.5) {};
			
			\draw[edge] (A) -- (B);
			\draw[edge] (A) -- (C);
			\draw[edge] (D) -- (B);
			\draw[edge] (C) -- (D);
			
			\draw[edge] (E) -- (F);
			\draw[edge] (F) -- (H);
			\draw[edge] (E) -- (G);
			\draw[edge] (G) -- (H);
			
			\draw[edge] (A) -- (E);
			\draw[edge] (F) -- (B);
			\draw[edge] (C) -- (G);
			\draw[edge] (D) -- (H);
			
			\draw[edge] (I) -- (E);
			\draw[edge] (I) -- (F);
			\draw[edge] (I) -- (G);
			\draw[edge] (I) -- (H);
			
			\draw[edge,red] (A) -- (F);
			\draw[edge,red] (B) -- (E);
			
			\draw[edge,red] (A) -- (G);
			\draw[edge,red] (C) -- (E);
			
			\draw[edge,red] (B) -- (H);
			\draw[edge,red] (F) -- (D);
			
			\draw[edge,red] (G) -- (D);
			\draw[edge,red] (C) -- (H);
			
			\draw[edge,red] (A) to[out=115,in=152,looseness=2] (D);
			\draw[edge,red] (B) to[out=65,in=26,looseness=2] (C);
			
		\end{tikzpicture}%
			}
		\caption{$A_4$}
	\end{subfigure}
	\hfill 
	\begin{subfigure}[b]{0.45\textwidth}
		\centering 
		\resizebox{\linewidth}{!}{%
        \begin{tikzpicture}[
			scale=0.7,
			vertex/.style={
				circle,
				draw=black,
				fill=black,
				inner sep=1.4pt,
				line width=0.8pt
			},
			edge/.style={
				draw=black,
				line width=0.9pt
			}
			]
			
			\node[vertex] (A) at (0,0) {};
			\node[vertex] (B) at (3,0) {};
			\node[vertex] (C) at (1.5,1.2) {};
			
			\node[vertex] (D) at (0.2,2.4) {};
			\node[vertex] (E) at (2.8,2.4) {};
			\node[vertex] (F) at (1.5,3.6) {};
			
			\node[vertex] (G) at (0,4.8) {};
			\node[vertex] (H) at (3,4.8) {};
			\node[vertex] (I) at (1.5,6.5) {};
			
			\node[vertex] (J) at (-1,2.4) {};
			\node[vertex] (K) at (4,2.4) {};
			
			\draw[edge] (A) -- (B);
			\draw[edge] (A) -- (C);
			\draw[edge] (C) -- (B);
			\draw[edge] (C) -- (D);
			\draw[edge] (C) -- (E);
			\draw[edge] (D) -- (E);
			\draw[edge] (F) -- (D);
			\draw[edge] (F) -- (E);
			\draw[edge] (F) -- (G);
			\draw[edge] (F) -- (H);
			\draw[edge] (H) -- (G);
			\draw[edge] (I) -- (G);
			\draw[edge] (H) -- (I);
				
			\draw[edge] (A) to[out=150,in=195,looseness=1.4] (I);
			\draw[edge] (B) to[out=30,in=345,looseness=1.4] (I);
			
			\draw[edge] (J) -- (D);
			\draw[edge] (J) -- (A);
			\draw[edge] (J) -- (G);
			
			\draw[edge] (K) -- (E);
			\draw[edge] (K) -- (B);
			\draw[edge] (K) -- (H);
			
			\draw[edge, red] (A) -- (D);
			\draw[edge, red] (C) -- (J);
			
			\draw[edge, red] (B) -- (E);
			\draw[edge, red] (C) -- (K);
			
			\draw[edge, red] (D) -- (G);
			\draw[edge, red] (J) -- (F);
			
			\draw[edge, red] (E) -- (H);
			\draw[edge, red] (F) -- (K);
			
			\draw[edge,red] (A) to[out=135,in=220,looseness=1.2] (G);
			\draw[edge,red] (J) to[out=95,in=212,looseness=1.2] (I);
			
			\draw[edge,red] (B) to[out=45,in=320,looseness=1.2] (H);
			\draw[edge,red] (K) to[out=75,in=328,looseness=1.2] (I);
			
		\end{tikzpicture}%
        }
		\caption{$A_5$}
	\end{subfigure}
	\caption{Possible connected components of the vital extremal graphs in
		\(\mathcal{M}_1(7,s)\).} 
	\label{figure1}
\end{figure}
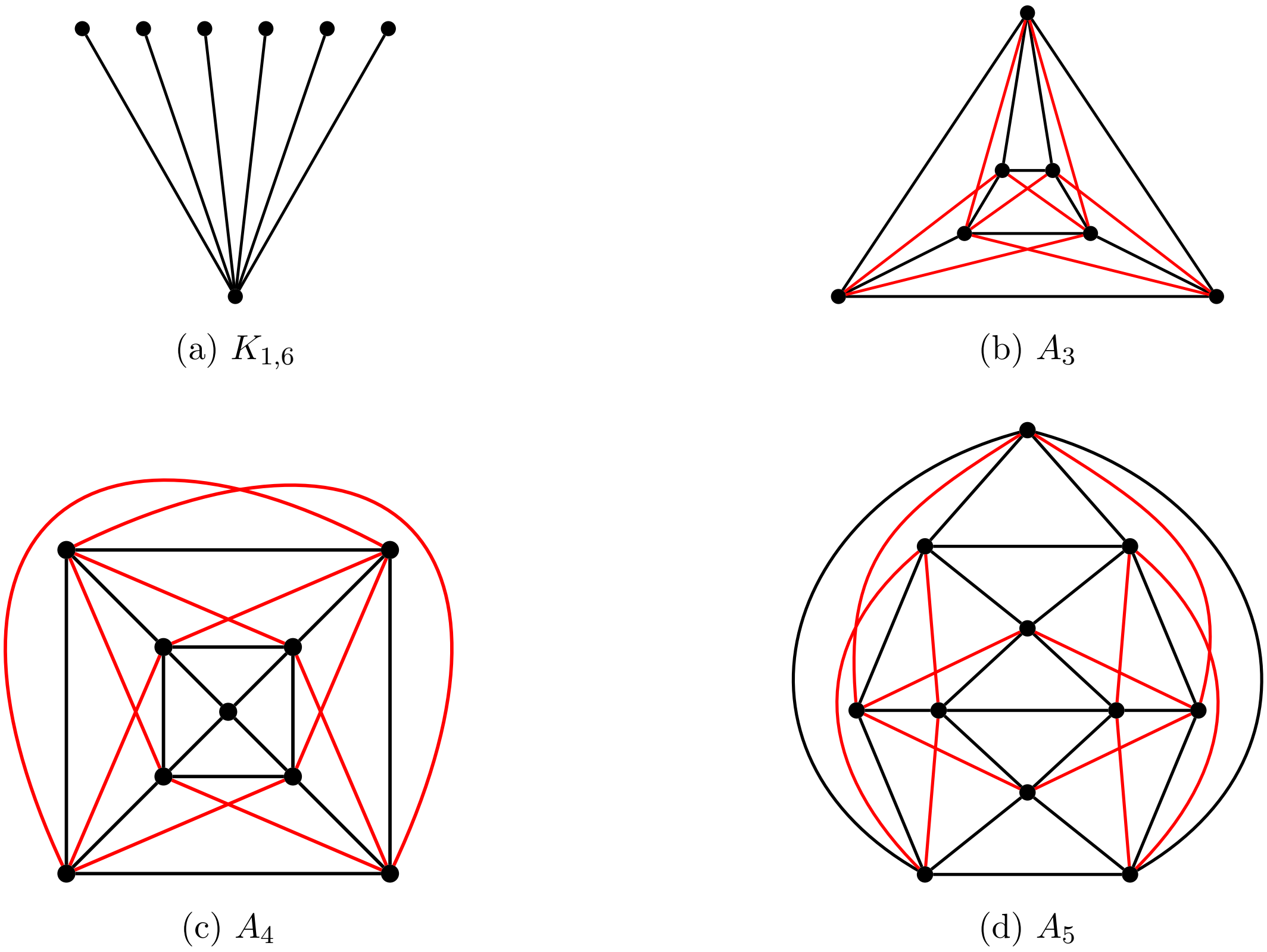

Now, we turn to the cases where \(d\in\{7,8\}\). In these cases, a more complex analysis is required to determine the maximum size of edge-extremal graphs in \(\mathcal{M}_1(d,s)\).

We consider first the case in which \(d=7\). Let \(A_3\), \(A_4\), and \(A_5\) be the graphs depicted in Figure~\ref{figure1}.
We will define three families of graphs, called vital extremal graphs, in terms of the graphs $K_{1,6}$, \(A_3\), \(A_4\), and \(A_5\).


\begin{defn}
Let $s\geq 2$ be an integer. A graph \(G\) in $\mathcal{M}_1(7,s)$ is vital extremal if \(G\) is isomorphic to
\[
\left\{
\begin{array}{@{}l@{\qquad}r@{}}

	\lfloor \dfrac{s-1}{5} \rfloor A_5
	+\bigl((s-1)\bmod 5\bigr)K_{1,6},
	& \text{when } \bigl((s-1)\bmod 5\bigr)\le 2, \\[6pt]
	\lfloor \dfrac{s-1}{5} \rfloor A_5+A_3,
	& \text{when} \bigl((s-1)\bmod 5\bigr)=3, \\[6pt]
	\lfloor \dfrac{s-1}{5} \rfloor A_5+A_4,
	& \text{when } \bigl((s-1)\bmod 5\bigr)=4.
\end{array}
\right.
\]
\end{defn}

Let  $C$ be a cycle  in a plane graph $G$. The Jordan Curve Theorem guarantees that $C$ divides the plane into two connected regions.
We denote the bounded interior region by $\operatorname{int}(C)$ and the unbounded exterior region by $\operatorname{ext}(C)$.
The following separation property of cycles in planar graphs will be used  throughout the proof.

\begin{Lemma}\label{lemma2.6}\cite{diestel2017graph}
	Let \(C\) be a cycle in a plane graph \(G\). If \(u\in \operatorname{int}(C)\) and \(v\in \operatorname{ext}(C)\),
    then \(uv\notin E(G)\).
\end{Lemma}
	
 The lemma below will serve as a key ingredient in the proof of Theorem~\ref{thm1} when $d=7$.

\begin{Lemma}\label{lemma3}
	There is no \(1\)-planar graph \(G\) such that \(n(G)=7\), \(\Delta(G)<7\), \(\nu(G)=3\), and \(e(G)=20\).
\end{Lemma}

\begin{proof}
	Suppose, to the contrary, that such a graph \(G\) exists. Since \(e(G)=20=4n(G)-8\), the graph \(G\) is optimal \(1\)-planar. By Theorem~\ref{lemma2.2}, deleting all crossing edges from \(G\) yields a planar drawing in which every face has degree \(4\). Denote this plane graph by \(S_G\).
	
	\begin{claim}
		\(\Delta(S_G)\le 3\).
	\end{claim}
	
	\begin{proof}
		Suppose that there exists a vertex \(v\in V(S_G)\) such that \(d_{S_G}(v)\ge 4\). Then \(v\) is incident with at least four faces of \(S_G\). By Theorem~\ref{lemma2.2}, in the original optimal \(1\)-planar graph \(G\), each face of \(S_G\) incident with \(v\) contributes one additional crossing edge incident with \(v\). Hence \(d_G(v)\ge 2d_{S_G}(v)\ge 8\), which contradicts the fact  that \(\Delta(G)<7\).
	\end{proof}
	
	Since every face of \(S_G\) has degree \(4\), we have $4f(S_G)=2e(S_G)$.
	Combining with Euler's formula implies that \(e(S_G)=2n(S_G)-4=10\). Hence
	\begin{align}
	\sum_{v\in V(S_G)}d_{S_G}(v)=2e(S_G)=20.
	\end{align}
	Together with \(\Delta(S_G)\le 3\), this implies that the degree sequence of \(S_G\) must be
	\begin{align}
	 3,3,3,3,3,3, 2.
	 \end{align}
	Thus, there is exactly one vertex of degree \(2\) in  \(S_G\). Therefore, among the vertices of degree \(3\),
   there are four vertices that are not adjacent to the vertex of degree 2. Let $t$ be one of these four vertices.
   Then every vertex in \(N_{S_G}(t)\) has degree \(3\). Let \(N_{S_G}(t)=\{x_1,x_2,x_3\}\), and denote the remaining three vertices by \(y_1,y_2,y_3\). Since \(S_G\) is triangle-free, the set \(\{x_1,x_2,x_3\}\) is an independent set.

   			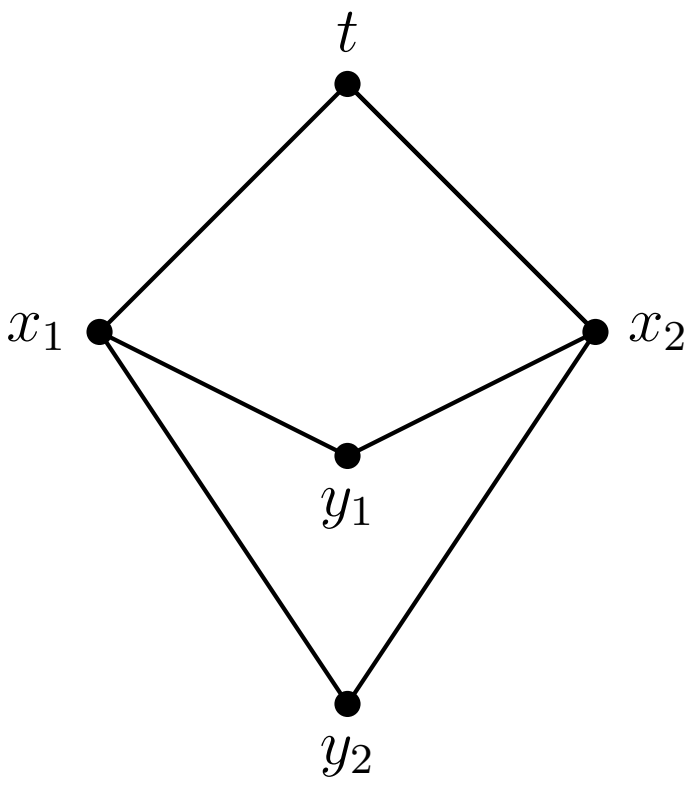
\begin{figure}[htbp]
			\centering 
			\begin{tikzpicture}
				[
				scale=0.82,
				edge/.style={
					draw=black,
					line width=0.8pt
				}
				]
				\fill (0,0) circle (3pt);
				\node[left=2pt] at (0,0) {\(x_1\)};
				
				\fill (4,0) circle (3pt);
				\node[right=2pt] at (4,0) {\(x_2\)};
				
				\fill (2,2) circle (3pt);
				\node[above=2pt] (B) at (2,2) {\(t\)};
				
				\fill (2,-3) circle (3pt);
				\node[below=2pt]  at (2,-3) {\(y_2\)};
				
				\fill (2,-1) circle (3pt);
				\node[below=2pt] at (2,-1) {\(y_1\)};
				
				\draw [edge] (0,0) -- (2,-3);
				\draw [edge] (0,0) -- (2,2);
				\draw [edge] (2,2) -- (4,0);
				\draw [edge] (2,2) -- (4,0);
				\draw [edge] (2,-3) -- (4,0);
				\draw [edge] (2,-1) -- (4,0);
				\draw [edge] (2,-1) -- (0,0);
				
			\end{tikzpicture}
			\caption{The graph $C\cup D$.}
			\label{figure2}
		\end{figure}
	
	\begin{claim}\label{claim2}
		For any distinct \(i, j\in\{1,2,3\}\),
		\[
		|N_{S_G}(x_{i})\cap N_{S_G}(x_{j}) \cap\{y_1,y_2,y_3\}|\le1.
		\]
	\end{claim}
	
	\begin{proof}
		Suppose, to the contrary, that two vertices among \(\{x_1,x_2,x_3\}\) have two common neighbors in \(\{y_1,y_2,y_3\}\). Without loss of generality, assume that \(x_1\) and \(x_2\) have common neighbors \(y_1\) and \(y_2\). Let $C$ denote the cycle $tx_1y_2x_2t$ and $D$ denote the cycle $tx_1y_1x_2t$. To show that the degree sequence of $S_G$ cannot be $3,3,3,3,3,3,2$, we consider two cases depending on whether $y_1$ is in $int(C)$.
		
		\medskip
		
		\noindent\textbf{Case 1.}
		Suppose that \(y_1\in \operatorname{int}(C)\), as shown in Figure~\ref{figure2}.
		
			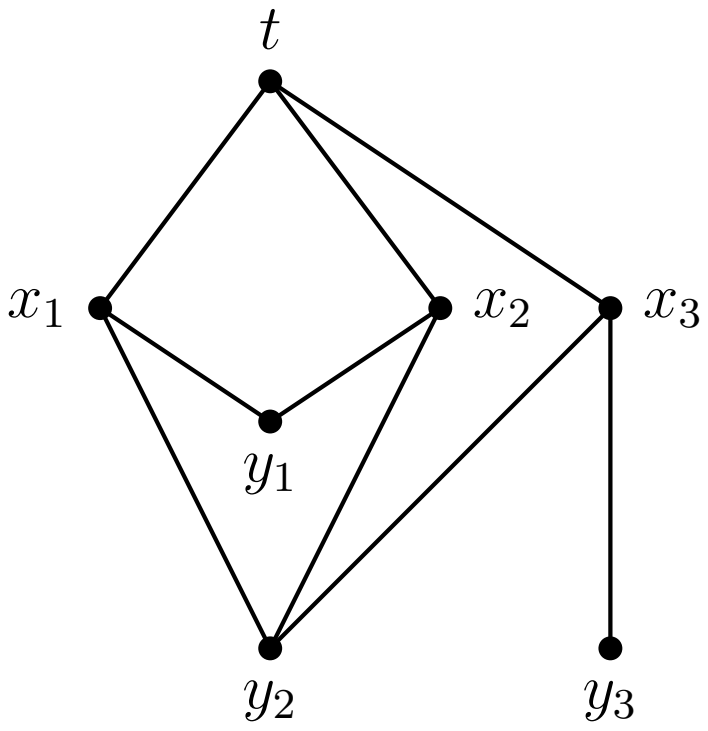
\begin{figure}[ht]
			\centering
			\begin{subfigure}{0.45\textwidth}
				\centering
				\begin{tikzpicture}
					[
					scale=0.75,
					edge/.style={
						draw=black,
						line width=0.8pt
					}
					]
					\fill (0.5,0) circle (3pt);
					\node[left=2pt] at (0.5,0) {\(x_1\)};
					
					\fill (3.5,0) circle (3pt);
					\node[right=2pt] at (3.5,0) {\(x_2\)};
					
					\fill (2,2) circle (3pt);
					\node[above=2pt] (B) at (2,2) {\(t\)};
					
					\fill (2,-3) circle (3pt);
					\node[below=2pt]  at (2,-3) {\(y_2\)};
					
					\fill (2,-1) circle (3pt);
					\node[below=2pt] at (2,-1) {\(y_1\)};
					
					\fill (5,0) circle (3pt);
					\node[right=2pt] at (5,0) {\(x_3\)};
					
					\fill (5,-3) circle (3pt);
					\node[below=2pt] at (5,-3) {\(y_3\)};
					
					\draw [edge] (0.5,0) -- (2,-3);
					\draw [edge] (0.5,0) -- (2,2);
					\draw [edge] (2,2) -- (3.5,0);
					\draw [edge] (2,-3) -- (3.5,0);
					\draw [edge] (2,-1) -- (3.5,0);
					\draw [edge] (2,-1) -- (0.5,0);
					\draw [edge] (2,2) -- (5,0);
					\draw [edge] (2,-3) -- (5,0);
					\draw [edge] (5,-3) -- (5,0);
				\end{tikzpicture}
				\caption{The case where $d_{S_G}(y_1)=2$.} 
				\label{figure3(a)}
			\end{subfigure}
			\hfill
			\begin{subfigure}{0.45\textwidth}
				\centering
				\begin{tikzpicture}
					[
					scale=0.75,
					edge/.style={
						draw=black,
						line width=0.8pt
					}
					]
					\fill (0,0) circle (3pt);
					\node[left=2pt] at (0,0) {\(x_1\)};
					
					\fill (4,0) circle (3pt);
					\node[right=2pt] at (4,0) {\(x_2\)};
					
					\fill (2,2) circle (3pt);
					\node[above=2pt] (B) at (2,2) {\(t\)};
					
					\fill (2,-3) circle (3pt);
					\node[below=2pt]  at (2,-3) {\(y_2\)};
					
					\fill (2,-1) circle (3pt);
					\node[below=2pt] at (2,-1) {\(y_1\)};
					
					\fill (1.5,0) circle (3pt);
					\node[left=2pt] at (1.5,0) {\(x_3\)};
					
					\fill (2.5,0) circle (3pt);
					\node[right=2pt] at (2.5,0) {\(y_3\)};
					
					\draw [edge] (0,0) -- (2,-3);
					\draw [edge] (0,0) -- (2,2);
					\draw [edge] (2,2) -- (4,0);
					\draw [edge] (2,2) -- (4,0);
					\draw [edge] (2,-3) -- (4,0);
					\draw [edge] (2,-1) -- (4,0);
					\draw [edge] (2,-1) -- (0,0);
					\draw [edge] (2,2) -- (1.5,0);
					\draw [edge] (2,-1) -- (1.5,0);
					\draw [edge] (2.5,0) -- (1.5,0);
				\end{tikzpicture}
				\caption{The case where $d_{S_G}(y_1)=3$ and $y_1$ is adjacent to $x_3$.} 
				\label{figure3(b)}
			\end{subfigure}
			
			\vspace{0.3cm}
			
			\begin{subfigure}{0.45\textwidth}
				\centering
				\begin{tikzpicture}
					[
					scale=0.75,
					edge/.style={
						draw=black,
						line width=0.8pt
					}
					]
					\fill (0,0) circle (3pt);
					\node[left=2pt] at (0,0) {\(x_1\)};
					
					\fill (4,0) circle (3pt);
					\node[right=2pt] at (4,0) {\(x_2\)};
					
					\fill (2,2) circle (3pt);
					\node[above=2pt] (B) at (2,2) {\(t\)};
					
					\fill (2,-3) circle (3pt);
					\node[below=2pt]  at (2,-3) {\(y_2\)};
					
					\fill (2,-1) circle (3pt);
					\node[below=2pt] at (2,-1) {\(y_1\)};
					
					\fill (1.5,0) circle (3pt);
					\node[left=2pt] at (1.5,0) {\(x_3\)};
					
					\fill (2.5,0) circle (3pt);
					\node[right=2pt] at (2.5,0) {\(y_3\)};
					
					\draw [edge] (0,0) -- (2,-3);
					\draw [edge] (0,0) -- (2,2);
					\draw [edge] (2,2) -- (4,0);
					\draw [edge] (2,2) -- (4,0);
					\draw [edge] (2,-3) -- (4,0);
					\draw [edge] (2,-1) -- (4,0);
					\draw [edge] (2,-1) -- (0,0);
					\draw [edge] (2,2) -- (1.5,0);
					\draw [edge] (2,-1) -- (2.5,0);
					\draw [edge] (2.5,0) -- (1.5,0);
					\draw[edge,red] (2,-3) to[out=95,in=265,looseness=1.4] (1.5,0);
				\end{tikzpicture}
				\caption{The first case when $d_{S_G}(y_1)=3$ and $y_1$ is adjacent to $y_3$. } 
				\label{figure3(c)}
			\end{subfigure}
			\hfill
			\begin{subfigure}{0.45\textwidth}
				\centering
				\begin{tikzpicture}
					[
					scale=0.75,
					edge/.style={
						draw=black,
						line width=0.8pt
					}
					]
					\fill (0.5,0) circle (3pt);
					\node[left=2pt] at (0.5,0) {\(x_1\)};
					
					\fill (3.5,0) circle (3pt);
					\node[right=2pt] at (3.5,0) {\(x_2\)};
					
					\fill (2,2) circle (3pt);
					\node[above=2pt] (B) at (2,2) {\(t\)};
					
					\fill (2,-3) circle (3pt);
					\node[below=2pt]  at (2,-3) {\(y_2\)};
					
					\fill (2,-1) circle (3pt);
					\node[below=2pt] at (2,-1) {\(y_1\)};
					
					\fill (5,0) circle (3pt);
					\node[right =2pt] at (5,0) {\(x_3\)};
					
					\fill (2,0) circle (3pt);
					\node[left=2pt] at (2,0) {\(y_3\)};
					
					\draw [edge] (0.5,0) -- (2,-3);
					\draw [edge] (0.5,0) -- (2,2);
					\draw [edge] (2,2) -- (3.5,0);
					\draw [edge] (2,-3) -- (3.5,0);
					\draw [edge] (2,-1) -- (3.5,0);
					\draw [edge] (2,-1) -- (0.5,0);
					\draw [edge] (2,2) -- (5,0);
					\draw [edge] (2,-1) -- (2,0);
					\draw [edge] (5,0) -- (2,-3);
					\draw[edge,red] (2,0) to[out=20,in=165,looseness=1.2] (5,0);
				\end{tikzpicture}
				\caption{The second case when $d_{S_G}(y_1)=3$ and $y_1$ is adjacent to $y_3$.} 
				\label{figure3(d)}
			\end{subfigure}
			
			\caption{The four graphs in Case $1.$} 
		\end{figure}
		
		If \(d_{S_G}(y_1)=2\), then \(N_{S_G}(y_1)=\{x_1,x_2\}\), and hence \(y_1x_3\notin E(S_G)\). We claim that $x_3\in ext(C)$. Since \(d_{S_G}(x_3)=3\) and \(x_3\) is adjacent to \(t\), it follows that \(N_{S_G}(x_3)=\{t,y_2,y_3\}\). If \(x_3\in int(C)\), then the edge \(tx_3\) forces \(x_3\in int(D)\). By Lemma~\ref{lemma2.6}, we have \(x_3y_2\notin E(S_G)\), which contradicts with \(y_2\in N_{S_G}(x_3)\). Thus, \(x_3\in ext(C)\). Which implies that \(y_3\) is adjacent only to \(x_3\), and hence
		\(d_{S_G}(y_3)=1\), as illustrated in Figure~(\ref{figure3(a)}), contradicting the degree sequence of \(S_G\).
		
		Now suppose that \(d_{S_G}(y_1)=3\). Since \(S_G\) is triangle-free, \(y_1\) cannot be adjacent to both \(t\) and \(y_2\). Hence the third neighbor of \(y_1\) must be either \(x_3\) or \(y_3\).
		
			\noindent\textbf{Case 1.1.}
		 \(y_1x_3\in E(S_G)\). Thus, we have \(x_3\in int(D)\). By Lemma~\ref{lemma2.6}, we have \(x_3y_2\notin E(S_G)\). Since \(d_{S_G}(x_3)=3\), it follows that \(x_3y_3\in E(S_G)\), forcing \(d_{S_G}(y_3)=1\), as illustrated in Figure~(\ref{figure3(b)}), a contradiction.
		
			\noindent\textbf{Case 1.2.}
		 \(y_1y_3\in E(S_G)\). Therefore, \(y_3\in int(C)\). Since \(d_{S_G}(x_3)=3\), the vertex \(x_3\) must be adjacent to both \(y_2\) and \(y_3\).  If \(x_3\in \operatorname{int}(C)\), then the edge \(tx_3\) forces \(x_3\in int(D)\). Hence Lemma~\ref{lemma2.6} gives \(x_3y_2\notin E(S_G)\), which contradicts  \(y_2\in N_{S_G}(x_3)\). See Figure~(\ref{figure3(c)}). If \(x_3\in \operatorname{ext}(C)\),
 then Lemma~\ref{lemma2.6} gives \(x_3y_3\notin E(S_G)\), which contradicts \(y_3\in N_{S_G}(x_3)\) as shown in Figure~(\ref{figure3(d)}).
		
		\medskip
		
		\noindent\textbf{Case 2.}
		Suppose that \(y_1\in ext(C)\). We can assume that $y_2\notin int(D)$. Otherwise, due to the symmetry between $y_1$ and $y_2$,
		we could turn to Case 1.
		
		Since the edge \(tx_3\in E(S_G)\), Lemma~\ref{lemma2.6} forces the vertex \(x_3\) to lie inside the cycle \(y_2x_1y_1x_2y_2\).
        Otherwise, the edge \(tx_3\)  would cross this cycle. By symmetry, we may assume that \(x_3\in int(D)\).
        Since \(d_{S_G}(x_3)=3\) and \(x_3\) is adjacent to \(t\),
        we have
		$\left|N_{S_G}(x_3)\cap\{y_1,y_2,y_3\}\right|$ $=2.$
		If \(x_3y_2\in E(S_G)\), then $x_3y_2$ is a crossing edge in $S_G$, a contradiction.  Hence \(x_3y_2\notin E(S_G)\), and thus
        \(x_3y_1,x_3y_3\in E(S_G)\). It follows that \(y_3\) is adjacent only to \(x_3\),
        and hence \(d_{S_G}(y_3)=1\) as shown in Figure~\ref{figure4}, contradicting the degree sequence of \(S_G\).
		
			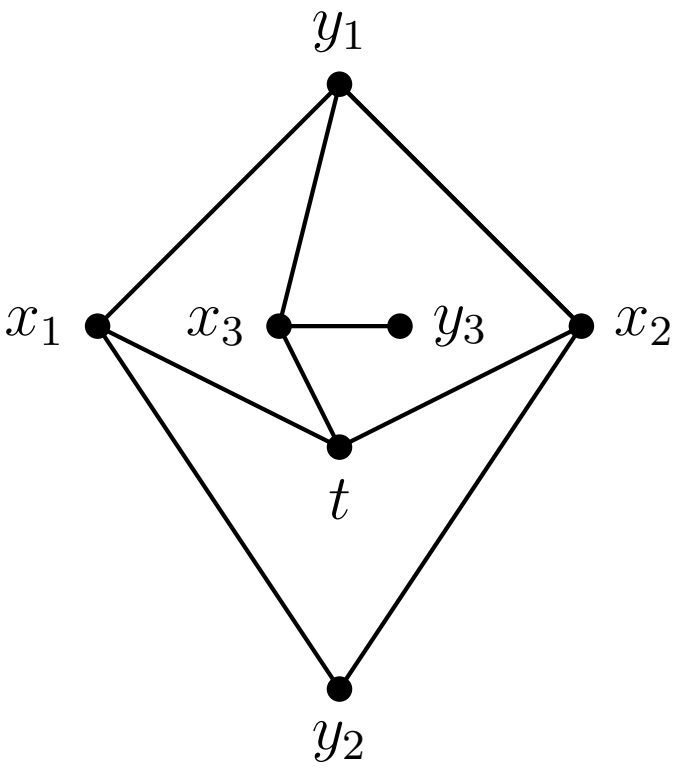
\begin{figure}[ht]
			\centering 
			\begin{tikzpicture}
				[
				scale=0.8,
				edge/.style={
					draw=black,
					line width=0.8pt
				}
				]
				\fill (0,0) circle (3pt);
				\node[left=2pt] at (0,0) {\(x_1\)};
				
				\fill (4,0) circle (3pt);
				\node[right=2pt] at (4,0) {\(x_2\)};
				
				\fill (2,2) circle (3pt);
				\node[above=2pt] (B) at (2,2) {\(y_1\)};
				
				\fill (2,-3) circle (3pt);
				\node[below=2pt]  at (2,-3) {\(y_2\)};
				
				\fill (2,-1) circle (3pt);
				\node[below=2pt] at (2,-1) {\(t\)};
				
				\fill (1.5,0) circle (3pt);
				\node[left=2pt] at (1.5,0) {\(x_3\)};
				
				\fill (2.5,0) circle (3pt);
				\node[right=2pt] at (2.5,0) {\(y_3\)};
				
				\draw [edge] (0,0) -- (2,-3);
				\draw [edge] (0,0) -- (2,2);
				\draw [edge] (2,2) -- (4,0);
				\draw [edge] (2,2) -- (4,0);
				\draw [edge] (2,-3) -- (4,0);
				\draw [edge] (2,-1) -- (4,0);
				\draw [edge] (2,-1) -- (0,0);
				\draw [edge] (2,2) -- (1.5,0);
				\draw [edge] (2,-1) -- (1.5,0);
				\draw [edge] (2.5,0) -- (1.5,0);
				
			\end{tikzpicture}
			\caption{The graph in case 2.}
			\label{figure4}
		\end{figure}

		Therefore, Claim \ref{claim2} holds. That is any two vertices among \(\{x_1,x_2,x_3\}\) have at most one common neighbor in \(\{y_1,y_2,y_3\}\).
	\end{proof}
	
Since \(d_{S_G}(x_i)=3\) for each \(i\in\{1,2,3\}\) and \(tx_i\in E(S_G)\), we have\newline
$\left|N_{S_G}(x_i)\cap\{y_1,y_2,y_3\}\right|$ $=2$
for every \(i\in\{1,2,3\}\). Together with Claim~\ref{claim2}, this implies that
\begin{align}
\left|N_{S_G}(x_i)\cap N_{S_G}(x_j)\cap\{y_1,y_2,y_3\}\right|=1
\end{align}
for any distinct \(i,j\in\{1,2,3\}\).

Next we show that \(\{y_1,y_2,y_3\}\) is an independent set. Suppose, to the contrary, that \(y_iy_j\in E(S_G)\) for some distinct \(i,j\in\{1,2,3\}\). Since every pair among \(x_1,x_2,x_3\) has exactly one common neighbor in \(\{y_1,y_2,y_3\}\), there exists \(x_k\in\{x_1,x_2,x_3\}\), $k \in\{1, 2, 3\}$, adjacent to both \(y_i\) and \(y_j\). Consequently, \(x_ky_iy_jx_k\) forms a triangle in \(S_G\), contradicting the fact that \(S_G\) is triangle-free. Therefore, \(\{y_1,y_2,y_3\}\) is independent.
It follows that each vertex in \(\{y_1,y_2,y_3\}\) is adjacent to exactly two vertices in \(\{x_1,x_2,x_3\}\). Hence the degree sequence of \(S_G\) is \(3,3,3,3,2,2,2\), contradicting the previously established degree sequence \(3,3,3,3,3,3,2\).
Therefore, no such graph \(G\) exists, Lemma~\ref{lemma3} is proved.
\end{proof}

 With the help of Lemma~\ref{lemma3}, we are ready to determine the maximum size of 1-planar graphs
 with maximum degree less than 7 and matching number less than $s$.

\begin{thm}\label{thm3.1}
  Let \(G\) be a graph in $\mathcal{M}_1(7,s)$ for $s\geq 2$. Then
	\[
	e(G)
	\le
	6(s-1)
	+
	3\left\lfloor \frac{s-1}{5}\right\rfloor
	+
	\psi[\alpha]
	+
	2\phi[\alpha],
	\]
	where $\alpha=(s-1)\bmod 5$,
	$\psi(\alpha) = \Big\{
	\begin{array}{ll}
		1, & \text{if} \,\,\alpha=3,\\
		0, & \text{otherwise},
	\end{array}
	$
	and 	$\phi(\alpha) = \Big\{
	\begin{array}{ll}
		1, & \text{if}  \,\, \alpha=4,\\
		0, & \text{otherwise}.
	\end{array}
	$
	
	\noindent
	Moreover, if \(G\) is a vital extremal graph in $\mathcal{M}_1(7,s)$, then equality holds.
\end{thm}

\begin{proof}
	
	Suppose that \(G\) is an edge-extremal graph in \(\mathcal{M}_1(7,s)\) with the maximum number of star components and, subject to this condition that the maximum number of components isomorphic to \(A_3\), \(A_4\), or \(A_5\). We will show that every connected component of \(G\) is isomorphic to one of \(K_{1,6}\), \(A_3\), \(A_4\), and \(A_5\) (see Figure~\ref{figure1}).
	
	If not, suppose \(G\) has a connected component \(H\) not isomorphic to any of these four graphs. If \(H\) is a star, then \(H\) is isomorphic to \(K_{1,a}\) for some \(a\le 5\). Replacing \(H\) with a copy of \(K_{1,6}\) produces a graph in \(\mathcal{M}_1(7,s)\) with the same matching number and strictly more edges, contradicting the edge-extremality of \(G\). Hence \(H\) is not a star.
	
	Let \(\nu_1=\nu(H)\). By Lemma~\ref{lemma2.4}, the component \(H\) is factor-critical, and hence \(n(H)=2\nu_1+1\). Since \(H\) is \(1\)-planar, Theorem~\ref{lemma2.1} gives \(e(H)\le 4n(H)-8=8\nu_1-4\). If \(\nu_1\le 2\), $8\nu_1-4 \le 6\nu_1 $, then replacing \(H\) with \(\nu_1\) disjoint copies of \(K_{1,6}\) produces a graph in \(\mathcal{M}_1(7,s)\) with at least as many edges as G, but more stars, contradicting the choice of \(G\). Thus \(\nu_1\ge 3\).
	
	\medskip
	
	In the following, we will discuss different values of $\nu_1$ for $\nu_1 \geq 3$ to show that every connected component of \(G\) is
   isomorphic to one of  \(K_{1,6}\), \(A_3\), \(A_4\), or \(A_5\).
	
	\noindent\textbf{Case 1.} \(\nu_1=3\).
	In this case, \(n(H)=7\). By Theorem~\ref{lemma2.1}, \(e(H)\le 20\). By Lemma~\ref{lemma3},  \(e(H)\neq 20\),
   and hence \(e(H)\le 19\).
   As illustrated in  Figure~(\ref{figure3(b)}), the graph $A_3$ satisfies
   \(n(A_3)=7\), \(\nu(A_3)=3\), \(e(A_3)=19\) and \(\Delta(A_3)<7\). If \(H\) is not isomorphic to \(A_3\),
   then replacing \(H\) with a copy of \(A_3\) preserves the degree condition, does not increase the matching number,
   and with at least as many edges as $G$. This produces another edge-extremal graph with more components isomorphic to \(A_3\), contradicting the choice of \(G\).
	
	\medskip

	\noindent\textbf{Case 2.} \(\nu_1=4\).
	It follows that \(n(H)=9\). Since \(\Delta(H)<7\), we have \(e(H)\le 6n(H)/2=27\).
	
	\begin{claim}
		
		\(e(H)\neq 27\).
		
	\end{claim}
	
	\begin{proof}
		
		Suppose, to the contrary, that \(e(H)=27\). Then \(d_H(v)=6\) for every \(v\in V(H)\).
		We will show that such a graph does not exist.
		
		Assume  first that \(H\) is not maximal \(1\)-planar. By Theorem~\ref{lemma2.1}, an optimal \(1\)-planar graph on \(9\) vertices has \(28\) edges. Then an extra edge can be added to \(H\) such that the resulting graph \(H'\) is optimal \(1\)-planar. By Corollary~\ref{corollary2.1}, every vertex of \(H'\) is of even degree. However, adding one edge to $H$ increases the degree of exactly two vertices of $H$.
Thus,  two vertices in $H'$ are of degree 7.  This contradict to that every vertex of $H'$ is of even degree.
		
		Now, assume that  \(H\) is maximal \(1\)-planar. By Theorem~\ref{lemma2.3}, deleting all crossing edges from \(H\) yields a plane graph
  \(S_H\) whose faces have degree \(3\) or \(4\).
  Let $f_i(S_H)$ denote the number of $i$-face in $S_H$. Since $H$ is a maximal 1-planar graph, we have that
		\begin{align}
			e(S_H)=e(H)-2f_4(S_H). \label{equation5}
		\end{align}
		As $S_H$ is a plane graph and each face of $S_H$ has degree 3 or 4, Euler's formula implies that
		\begin{align}
			n(S_H)-e(S_H)+f_3(S_H)+f_4(S_H)=2.\label{equation6}
		\end{align}
		Moreover,
		\begin{align}
			2e(S_H)=3f_3(S_H)+4f_4(S_H).\label{equation7}
		\end{align}
		Noting that \(e(H)=27\) and \(n(S_H)=9\), combining equations (\ref{equation5}), (\ref{equation6}) and (\ref{equation7}), we get that
		 \(S_H\) has exactly two \(3\)-faces and six \(4\)-faces.

	\begin{figure}[ht]
		\centering 
		\begin{tikzpicture}
			[
			scale=0.82,
			vertex/.style={
				circle,
				draw=black,
				fill=black,
				inner sep=0pt,
				line width=0.8pt
			},
			edge/.style={
				draw=black,
				line width=0.9pt
			}
			]
			\fill (2,1.5) circle (3.5pt);
			\node[above=2pt] at (2,1.5) {\(u\)};
			
			\fill (0,0) circle (3.5pt);
			\node[below=2pt] (A) at (0,0) {\(w\)};
			
			\fill (4,0) circle (3.5pt);
			\node[below=2pt] (B) at (4,0) {\(x\)};
			
			\fill (0,3) circle (3.5pt);
			\node[above=2pt] (C) at (0,3) {\(y\)};
			
			\fill (4,3) circle (3.5pt);
			\node[above=2pt] (D) at (4,3) {\(z\)};
			
			\fill (6,1.5) circle (3.5pt);
			\node[above=2pt]  at (6,1.5) {};
			
			\fill (-2,1.5) circle (3.5pt);
			\node[above=2pt]  at (-2,1.5) {};
			
			\draw [edge] (0,0) -- (4,0);
			\draw [edge] (0,0) -- (2,1.5);
			\draw [edge] (4,0) -- (2,1.5);
			
			\draw [edge] (0,3) -- (2,1.5);
			\draw [edge] (4,3) -- (2,1.5);
			\draw [edge] (0,3) -- (4,3);
			
			\draw [edge] (-2,1.5) -- (0,0);
			\draw [edge] (-2,1.5) -- (0,3);
			\draw [edge] (6,1.5) -- (4,0);
			\draw [edge] (6,1.5) -- (4,3);
			
		\end{tikzpicture}
		\caption{The local structure of \(S_H\) related to the vertex \(u\).}
		\label{figure5}
	\end{figure}
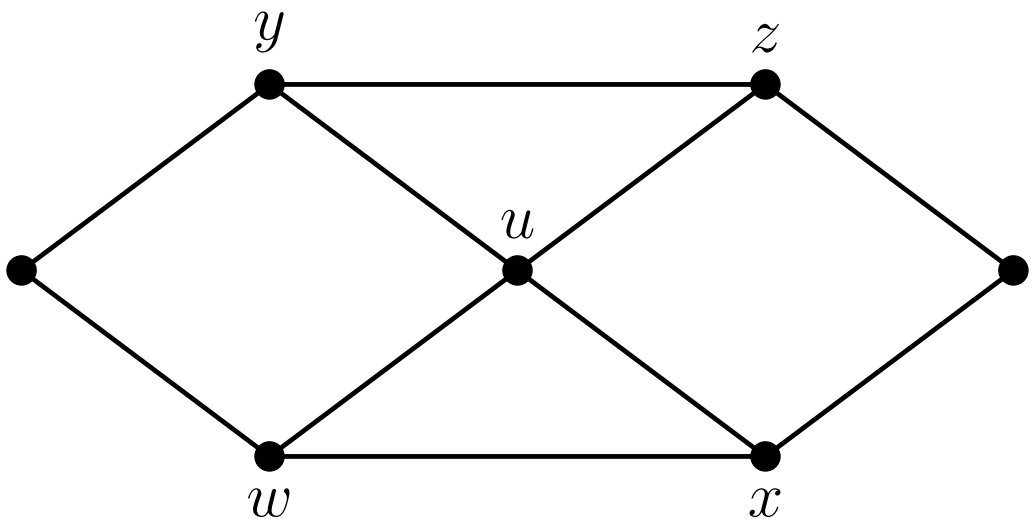
	
		For \(v\in V(S_H)\), let \(f^i_{S_H}(v)\) denote the number of \(i\)-faces adjacent to $v$ in \(S_H\). By Theorem~\ref{lemma2.3}, we have
		\begin{align}
		d_H(v)=f^3_{S_H}(v)+2f^4_{S_H}(v).
		\end{align}
		 Since \(d_H(v)=6\), each vertex in $S_H$ is incident with an even number of \(3\)-face.
         As \(S_H\) has two \(3\)-faces, some vertices of $S_H$ must be incident with 3-face.
         Hence, each vertex in $S_H$ is incident with zero or two 3-faces.
		
		Suppose that \(u\) is a vertex in $S_H$ incident with two \(3\)-faces. Then \(f^4_{S_H}(u)=2\), and hence \(d_{S_H}(u)=4\).
        Set \(N_{S_H}(u)=\{w,x,y,z\}\). Since \(H\) is maximal \(1\)-planar, the two \(3\)-faces incident with \(u\) cannot share an edge.
       Thus, we may assume that these two \(3\)-faces
       are \(uwx\) and \(uyz\), as illustrated in Figure~\ref{figure5}.
		Since these are the only two \(3\)-faces in \(S_H\), the vertex \(w\) is incident with exactly one \(3\)-face. Therefore, \(d_H(w)=1+2f^4_{S_H}(w)\), which is odd, contradicting \(d_H(w)=6\). This proves the claim.	
	\end{proof}

	Thus \(e(H)\le 26\). For the graph $A_4$ in Figure~(\ref{figure3(c)}), it holds that
   \(n(A_4)=9\), \(\nu(A_4)=4\), \(e(A_4)=26\) and \(\Delta(A_4)<7\). If \(H\) is not isomorphic to \(A_4\),
   then replacing \(H\) with a copy of \(A_4\) preserves the maximum degree, does not increase the matching number,
   and with at least as many edges as $G$. This yields another edge-extremal graph with more components isomorphic to \(A_4\),
   contradicting the choice of \(G\).
	
	\medskip
	
	\noindent\textbf{Case 3.} \(\nu_1=5\).
	Since $H$ is factor-critical  and \(\Delta(H)<7\), we have \(n(H)=11\) and \(e(H)\le 6n(H)/2=33\).
    For the graph $A_5$ in Figure~(\ref{figure3(d)}), \(n(A_5)=11\), \(\nu(A_5)=5\), \(e(A_5)=33\), and \(\Delta(A_5)<7\).
    If \(H\) is not isomorphic to \(A_5\), then replacing \(H\) with a copy of \(A_5\) gives
    another edge-extremal graph with more components isomorphic to \(A_5\), contradicting the choice of \(G\).
	
	\medskip
	
	\noindent\textbf{Case 4.} \(\nu_1\ge 6\).
	In this case, \(n(H)=2\nu_1+1\). Since \(\Delta(H)<7\), we have \(e(H)\le 6n(H)/2=6\nu_1+3\).
    We can replace $H$ with one copy of \(A_5\) together with \(\nu_1-5\) disjoint copies of \(K_{1,6}\),
    which preserves the maximum degree and does not increase the matching number. Moreover,
	
	\begin{align}
	e(A_5)+e((\nu_1-5)K_{1,6})
	=
	33+6(\nu_1-5)
	=
	6\nu_1+3
	\ge e(H).
	\end{align}
	This shows that the resulting graph has at least as many edges as $G$, but has more components isomorphic to \(A_5\) and \(K_{1,6}\),
    contradicting the choice of \(G\).

   By now, we have shown that  every connected component of \(G\)  in $\mathcal{M}_1(7,s)$ is isomorphic to
    \(K_{1,6}\), \(A_3\), \(A_4\), or \(A_5\). Among these four graphs,  $A_5$ has the maximum number of edges. Thus,
    the desired upper bound follows by choosing as many copies of \(A_5\) as possible
    and then using the optimal remaining component according to the value \((s-1)\bmod 5\).
    The vital extremal graphs attain exactly the bound. This completes the proof.
  \end{proof}

\begin{figure}[!htb]
	\centering
	\captionsetup{skip=2pt}
	\captionsetup[subfigure]{skip=2pt}
	
	\begin{subfigure}[b]{0.40\textwidth}
		\centering
		\includegraphics[width=\linewidth]{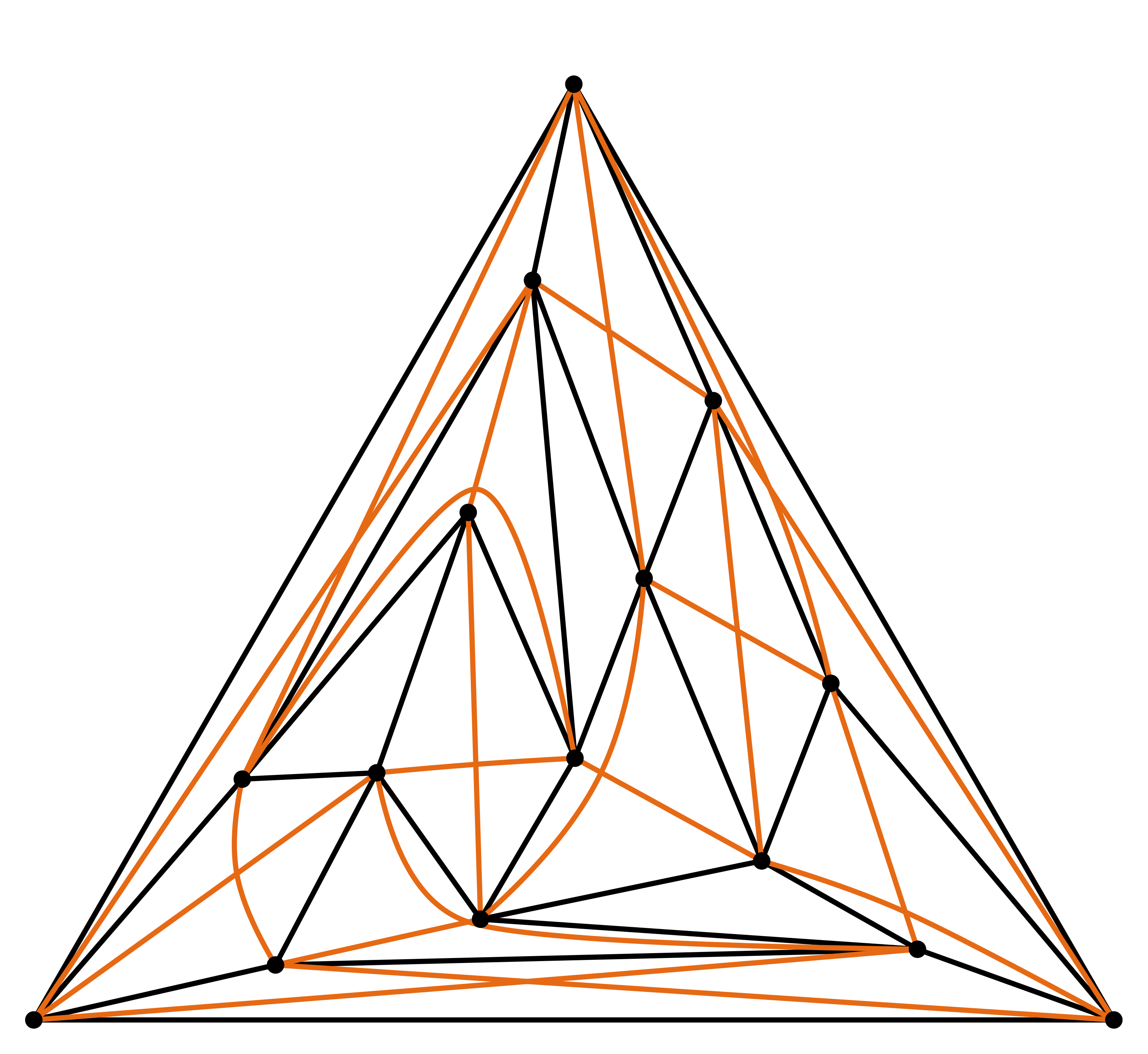}
		\caption{$B_7$}
		\label{fig:B7}
	\end{subfigure}
	\hspace{0.08\textwidth}
	\begin{subfigure}[b]{0.40\textwidth}
		\centering
		\includegraphics[width=\linewidth]{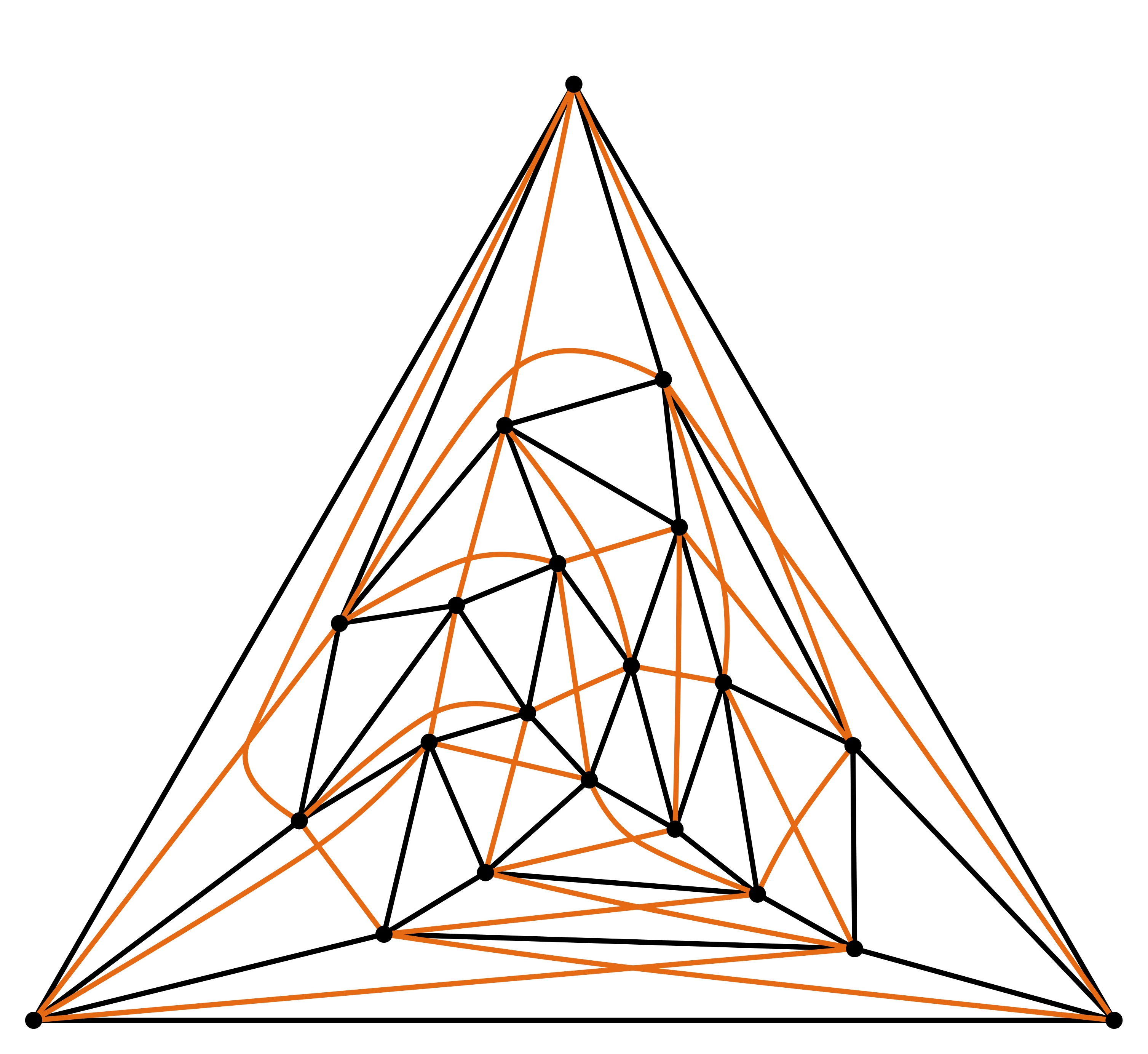}
		\caption{$B_{10}$}
		\label{fig:B10}
	\end{subfigure}
	\par\vspace{2mm}
	\begin{subfigure}[b]{0.48\textwidth}
		\centering
		\includegraphics[width=\linewidth]{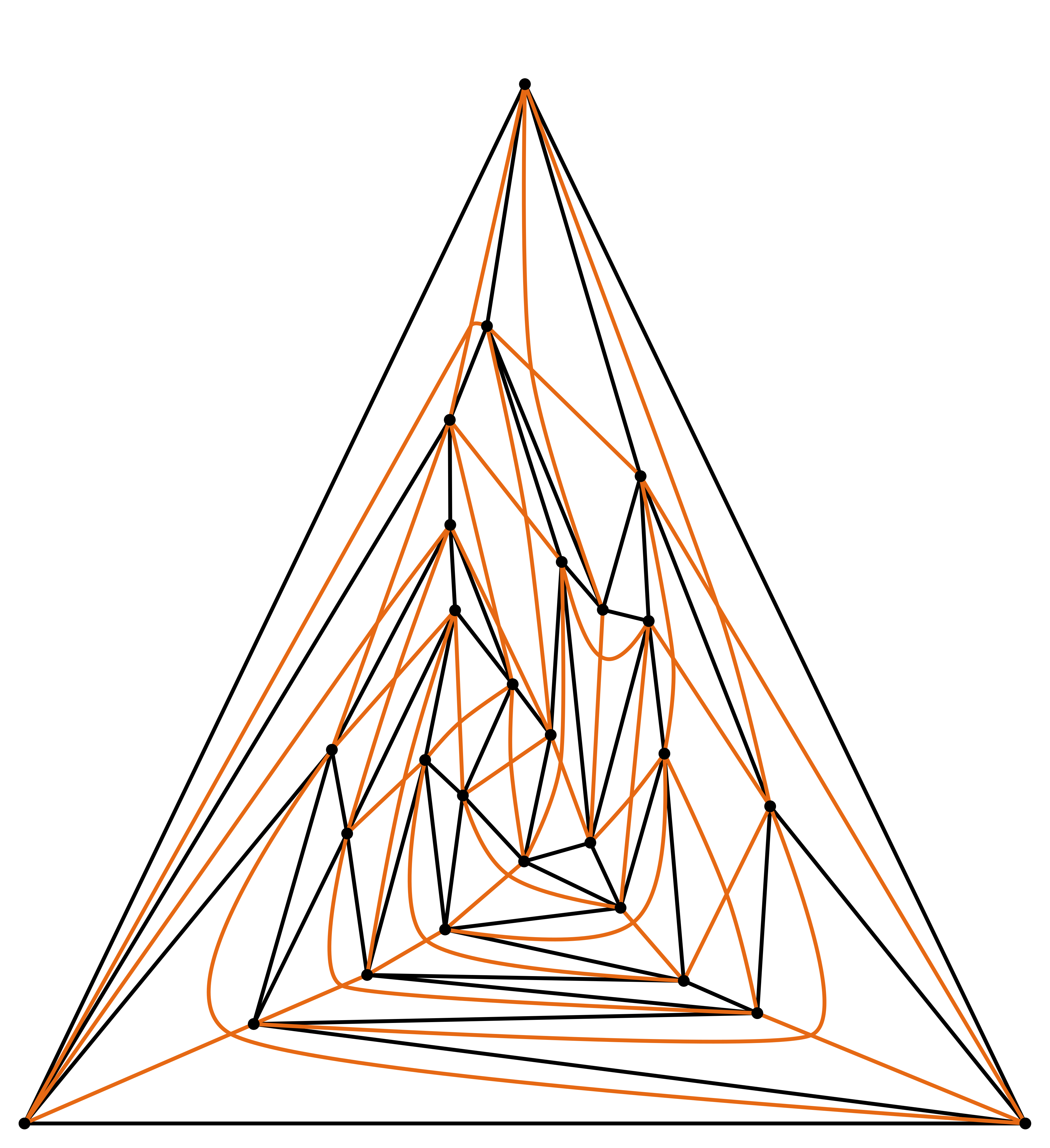}
		\caption{$B_{13}$}
		\label{fig:B13}
	\end{subfigure}
	
	\caption{ ($a$) The graph $B_7$ with $(\nu,e)=(7,50)$, ($b$) the graph $B_{10}$ with $(\nu,e)=(10,72)$
   and ($c$) the graph $B_{13}$ with $(\nu,e)=(13,94)$.}
	\label{fig:extremal-blocks}
\end{figure}

In the following we consider the case in which \(d=8\). Let \(B_7\), \(B_{10}\), and \(B_{13}\) be the graphs depicted in Figure~\ref{fig:extremal-blocks}.
We will define three families of graphs, called key extremal graphs, in terms of the graphs $K_{1,7}$, \(B_7\), \(B_{10}\), and \(B_{13}\).

\begin{defn}
	Let $s\geq 2$ be an integer and let $ \beta=(s-1)\bmod 13$. A graph \(G\) in $\mathcal{M}_1(8,s)$ is key extremal if \(G\) is isomorphic to
	\[
	\left\{
	\begin{array}{@{}l@{\qquad}r@{}}
		
		\lfloor \dfrac{s-1}{13} \rfloor B_{13}
		+ \beta K_{1,7},
		& \text{when } \beta\le 6, \\[6pt]
		\lfloor \dfrac{s-1}{13} \rfloor B_{13}+B_7 + ( \beta-7)K_{1,7},
		& \text{when } 7 \le  \beta \le 9, \\[6pt]
		\lfloor \dfrac{s-1}{13} \rfloor B_{13}+B_{10} + ( \beta-10)K_{1,7},
		& \text{when } 10 \le  \beta \le 12.
	\end{array}
	\right.
	\]
\end{defn}

%

  Let \(G\) be a 1-plane graph. The \emph{planarization} of \(G\), denoted by \(G^{\times}\), is the plane graph obtained from \(G\) by replacing each crossing point with a new vertex of degree four.
A plane graph is called a \emph{triangulation} if every face, including the outer face, is bounded by a triangle. The following  properties of triangulations will be used  throughout the proof.

\begin{Lemma}\cite{thm:planar-triangulation}\label{thm3}
	Every simple planar graph with at least three vertices can be augmented to a  triangulation by adding edges while preserving planarity.
\end{Lemma}

\begin{Lemma}\cite{diestel2017graph}\label{lemma3.8}
	Let $G$ be a triangulation of a plane graph with $n\ge 3$ vertices. Then
	\[
	e(G)=3n-6
	\quad\text{and}\quad
	f(G)=2n-4,
	\]
where $f(G)$ is the number of faces of $G$.
\end{Lemma}

We are now ready to determine the maximum size of 1-planar graphs
with maximum degree less than 8 and matching number less than $s$.

  \begin{thm}\label{thm3.2}
	Let $G$ be a graph in \(\mathcal{M}_1(8,s)\). Then
	\[e(G)\le
	7(s-1)+3\left\lfloor\frac{s-1}{13}\right\rfloor
	+\eta(\beta)
	+2\theta(\beta),
	\]
	where $\beta=(s-1)\bmod 13$,
$\eta(\beta) = \Big\{
\begin{array}{ll}
	1, & \text{if} \,\,7 \le \beta \le 9,\\
	0, & \text{otherwise},
\end{array}
$\\
and 	$\theta(\beta) = \Big\{
\begin{array}{ll}
	1, & \text{if}  \,\, 10 \le \beta \le 12,\\
	0, & \text{otherwise}.
\end{array}
$
	Moreover, if \(G\) is a key extremal graph in $\mathcal{M}_1(8,s)$, then equality holds.
\end{thm}

 \begin{proof}
 		Suppose that \(G\) is an edge-extremal graph in \(\mathcal{M}_1(8,s)\) with the maximum number of star components and,
    subject to this condition that the maximum number of components isomorphic to $B_7$, $B_{10}$, or $B_{13}$.
    We will show that every connected component of \(G\) is isomorphic to one of  $K_{1,7}$, $B_7$, $B_{10}$, and $B_{13}$.

 	Suppose that \(G\) has a connected component \(H\) that is not isomorphic to \(K_{1,7}\), \(B_7\), \(B_{10}\), or \(B_{13}\).
   If \(H\) is a star, then \(H\) is isomorphic to \(K_{1,b}\), where $0 \le b \le 6$.
   In this case, replacing \(H\) with a copy of \(K_{1,7}\) yields a graph with maximum degree less than \(8\)
   and the same matching number as \(G\), but with strictly more edges than \(G\).
   This contradicts to the edge-extremality of \(G\) in \(\mathcal{M}_1(8,s)\). Hence \(H\) is not a star.
 	
    Let \(\nu_1\) be the size of a maximum matching in \(H\). By Lemma~\ref{lemma2.4}, \(H\) is factor-critical.

  \begin{claim}\label{claim4}
	Let
	$
	e(H)=7\nu_1+k.
	$
	Then \(1\le k\le 3\), and
	\begin{equation}\label{eq:claim4-bounds}
		k=1\Longrightarrow \nu_1\ge 7,\qquad
		k=2\Longrightarrow \nu_1\ge 10,\qquad
		k=3\Longrightarrow \nu_1\ge 13.
	\end{equation}
\end{claim}

\begin{proof}
	Since \(\Delta(H)\le 7\) and \(n(H)=2\nu_1+1\), we have
	$2(7\nu_1+k)=2e(H)\le 7n(H)=7(2\nu_1+1).$
	Thus \(2k\le 7\), and hence \(k\le 3\). Next,
	we prove that \(k\ge 1\). Suppose first that \(k\le0\). Replacing
	the component \(H\) of \(G\) by the disjoint union
	\(\nu_1K_{1,7}\) preserves \(1\)-planarity, the maximum-degree bound,
	and the total matching number, while it does not decrease the number of
	edges.
	The resulting graph has more components isomorphic to \(K_{1,7}\). This contradicts the choice of \(G\).
    Therefore \(k\ge 1\),
	and hence
	$1\le k\le 3.$
	
	Fix a \(1\)-planar drawing of \(H\) with \(c\) crossings, and let
	\(H^{\times}\) be its planarization. The vertices inherited from \(H\)
	are called \emph{true vertices}, and the vertices introduced at
	crossings are called \emph{false vertices}.  By
	Theorem~\ref{thm3}, \(H^{\times}\) can be augmented to a
	triangulation \(H_p\) by adding an edge set \(A\). Let
	$a=|A|.$
	A triangular face of $H_p$ is called \emph{true} if all its boundary vertices are true vertices, and \emph{false} otherwise.
	Each crossing adds one vertex and two edges in the planarization.
	Consequently,
	\begin{align}
		n(H_p)&=2\nu_1+1+c, \label{eq:Hp-order}\\
		e(H_p)&=7\nu_1+k+2c+a. \label{eq:Hp-size}
	\end{align}
	Since \(H_p\) is a triangulation, by Lemma~\ref{lemma3.8}, we obtain
	$e(H_p)=3n(H_p)-6.$
	Combining  \eqref{eq:Hp-order} and
	\eqref{eq:Hp-size}, we obtain
	\begin{equation}\label{eq:crossing-number}
		c=\nu_1+k+a+3.
	\end{equation}
	Moreover, by Lemma~\ref{lemma3.8}, we have
	\begin{equation}\label{eq:Hp-faces}
		f(H_p)=2n(H_p)-4=4\nu_1+2c-2.
	\end{equation}
	
	For \(i\in\{0,1,2,3\}\), let \(f_i\) denote the number of triangular
	faces of \(H_p\) containing exactly \(i\) false vertices. Let
	\(p:=f_0\), which is the number of true triangular faces. For
	\(j\in\{0,1,2\}\), let \(a_j\) denote the number of edges of \(A\)
	having exactly \(j\) false endpoints. Then
	$a=a_0+a_1+a_2.$
   Every false vertex has degree four in \(H^{\times}\). Since the edges in \(A\) are added to obtain \(H_p\), hence,
   the sum of the degrees of all false vertices in \(H_p\) is
  $4c+a_1+2a_2.$
 For \(f_i\) denote the number of triangular
 faces of \(H_p\) containing exactly \(i\) false vertices, we get
\begin{equation}\label{eq:false-vertex-incidences}
	f_1+2f_2+3f_3=4c+a_1+2a_2.
\end{equation}
	No two false vertices are adjacent in \(H^{\times}\), since every edge
	of \(H\) is crossed at most once. Thus every edge of \(H_p\) joining
	two false vertices belongs to \(A\). Thus,
	\begin{equation}\label{eq:false-edge-incidences}
		f_2+3f_3=2a_2.
	\end{equation}
	It follows from \eqref{eq:false-vertex-incidences} and
	\eqref{eq:false-edge-incidences} that
	$f_1+f_2+f_3=4c+a_1+f_3\ge 4c.$
	Therefore, by \eqref{eq:crossing-number} and \eqref{eq:Hp-faces},
	\begin{align}
		p
		&=f(H_p)-(f_1+f_2+f_3) \nonumber\\
		&\le f(H_p)-4c \nonumber\\
		&=2(\nu_1-k-a-4).
		\label{eq:true-face-upper-bound}
	\end{align}
	
	Next, we compare the degree deficiency of \(H\) with  an $n$ vertices \(7\)-regular graph, denoted by $D_7(H)$. It is defined as
	\begin{align}
		D_7(H)
		&:=\sum_{v\in V(H)}\bigl(7-d_H(v)\bigr) \nonumber\\
		&=7n(H)-2e(H) \nonumber\\
		&=7-2k.
		\label{eq:degree-deficiency}
	\end{align}
	Since every vertex of degree at most six contributes at least one to
	\(D_7(H)\), the graph \(H\) contains at least
	\begin{equation}\label{eq:degree-seven-count}
		n(H)-D_7(H)=2\nu_1+2k-6
	\end{equation}
	vertices of degree seven.
	
  Let \(S\) denote the vertex set such that for any $v \in S$ satisfies
  $d_H(v)=7,$
  no edge of \(A\) is incident with \(v\) and no  face of
  \(H_p\) incident with \(v\) contains two false vertices.
	Since at most \(2a\) true vertices are incident with edges of \(A\),
	by \eqref{eq:degree-seven-count},
	\begin{align}
		|S|
		&\ge 2\nu_1+2k-6-2a.
		\label{eq:S-lower-bound}
	\end{align}
	
	For a true vertex \(v\), let \(T(v)\) denote the number of true
	triangular faces incident with \(v\). We claim that
	\[
	T(v)\ge 1
	\qquad\text{for every }v\in S.
	\]
	Indeed, planarization does not change the degree of a true vertex, and
	no edge of \(A\) is incident with \(v\). Thus
	$d_{H_p}(v)=d_H(v)=7.$
	Moreover, by the definition of \(S\), no triangular face incident with
	\(v\) contains two false vertices. Since \(v\) is not incident with an
	edge of \(A\), every false face incident with \(v\) contains a unique
	false neighbor \(x\) of \(v\) in \(H^{\times}\). Both faces incident
	with the edge \(vx\) are false. Hence the number of false faces incident
	with \(v\) is even. Since exactly seven triangular faces are incident
	with \(v\), at least one of them is true. This proves \(T(v)\ge 1\).
	Combining \eqref{eq:true-face-upper-bound} and
	\eqref{eq:S-lower-bound}, we obtain
	\begin{align}
		2\nu_1+2k-6-2a
		&\le |S| \nonumber\\
		&\le \sum_{v\in S}T(v) \nonumber\\
		&\le \sum_{v\in V(H)}T(v) \nonumber\\
		&=3p \nonumber\\
		&\le 6(\nu_1-k-a-4).
	\end{align}
	Therefore,
	\[
	4\nu_1\ge 8k+4a+18.
	\]
	Since \(\nu_1\) is an integer, it follows that
	\begin{equation}\label{eq:nu-general-lower-bound}
		\nu_1\ge 2k+a+5.
	\end{equation}
	
	We now apply \eqref{eq:nu-general-lower-bound} for
	\(k\in\{1,2,3\}\).
	
	If \(k=1\), then
	\[
	\nu_1\ge a+7\ge 7.
	\]
	
	If \(k=2\), then
	\[
	\nu_1\ge a+9.
	\]
	Thus, the only case in which \(\nu_1<10\) is
	$(\nu_1,k,a)=(9,2,0).$
	
	If \(k=3\), then
	\[
	\nu_1\ge a+11.
	\]
	Thus, the only cases in which \(\nu_1<13\) are
	$(\nu_1,k,a)\in
	\bigl\{(11,3,0),\allowbreak(12,3,0),\allowbreak(12,3,1)\bigr\}.$
	
	An exhaustive computer search shows that no graph satisfying the
	standing hypotheses exists for any of the parameter triples
	\[
	(9,2,0),\qquad
	(11,3,0),\qquad
	(12,3,0),\qquad
	(12,3,1).
	\]
	The source code, computational procedure, and verification logs are
	available in \cite{Chen-Li}.
	This proves the claim.
\end{proof}
   	
   	Now, we will complete the proof according to the value of \(\nu_1\).

   	\noindent\textbf{Case 1.} \(\nu_1\le 6\).
   	
   	In this case, by claim~\ref{claim4}, we get that
  	$e(H)\le 7\nu_1.$
   	We can replace \(H\) with \(\nu_1\) disjoint copies of \(K_{1,7}\).
   	This replacement preserves the maximum-degree bound and the matching number.
   	Moreover,
   	$e\bigl(\nu_1K_{1,7}\bigr)
   		=7\nu_1
   		\ge e(H).$
   	This shows that the resulting graph has at least as many edges as $G$, but has more components isomorphic to  \(K_{1,7}\),
   it  contradicts the choice of \(G\).
   	
   	\medskip
   	\noindent\textbf{Case 2.} \(7\le \nu_1\le 9\).
   	
   	In this case, by claim~\ref{claim4}, we have
   	$e(H)\le 7\nu_1+1.$
   	  As illustrated in  Figure~\ref{fig:extremal-blocks}(a), the graph $B_7$ satisfies
   	\(n(B_{7})=15\), \(\nu(B_7)=7\), \(e(B_7)=50\) and \(\Delta(B_7)<8\).
   	We can replace \(H\) with one copy of \(B_7\) together with
   	\(\nu_1-7\) disjoint copies of \(K_{1,7}\). This replacement preserves the
   	maximum-degree bound and the matching number. Moreover,
   	\begin{align}
   		e(B_7)+e\bigl((\nu_1-7)K_{1,7}\bigr)
   		&=50+7(\nu_1-7) \nonumber\\
   		&=7\nu_1+1 \nonumber\\
   		&\ge e(H).
   	\end{align}
   	This shows that the resulting graph has at least as many edges as $G$, but has more components isomorphic to \(B_7\) and \(K_{1,7}\),
   	contradicting the choice of \(G\).
   	
   	\medskip
   	\noindent\textbf{Case 3.} \(10\le \nu_1\le 12\).
   	
   	In this case, by claim~\ref{claim4}, we have
   	$e(H)\le 7\nu_1+2.$
   	  As shown in  Figure~\ref{fig:extremal-blocks}(b), the graph $B_{10}$ satisfies
   	\(n(B_{10})=21\), \(\nu(B_{10})=10\), \(e(B_{10})=72\) and \(\Delta(B_{10})<8\).
   	We can substitute \(H\) with one copy of \(B_{10}\) together with
   	\(\nu_1-10\) disjoint copies of \(K_{1,7}\). This substitution preserves the
   	maximum-degree bound and the matching number, and
   	\begin{align}
   		e(B_{10})+e\bigl((\nu_1-10)K_{1,7}\bigr)
   		&=72+7(\nu_1-10) \nonumber\\
   		&=7\nu_1+2 \nonumber\\
   		&\ge e(H).
   	\end{align}
   		This demonstrates that the resulting graph has no fewer edges than $G$, but contains a greater number of components isomorphic to \(B_{10}\) and \(K_{1,7}\), which contradicts the choice of \(G\).
   	
   	\medskip
   	\noindent\textbf{Case 4.} \(\nu_1\ge 13\).
   	
   	In this case, \(n(H)=2\nu_1+1\). Since \(\Delta(H)<8\), the Handshaking
   	Lemma gives
   	\[
   	e(H)
   	\le
   	\left\lfloor\frac{7n(H)}{2}\right\rfloor
   	=
   	\left\lfloor\frac{7(2\nu_1+1)}{2}\right\rfloor
   	=
   	7\nu_1+3.
   	\]
   As shown in Figure~\ref{fig:extremal-blocks}(c),  the graph $B_{13}$ has 	\(n(B_{13})=27\), \(\nu(B_{13})=13\), \(e(B_{13})=94\) and \(\Delta(B_{13})<8\).
 It is possible to replace  \(H\) with a single copy of \(B_{13}\)  together with
 \(\nu_1-13\) disjoint copies of \(K_{1,7}\).  Such a replacement does not change the maximum-degree bound or the matching number. Furthermore,
   	\begin{align}
   		e(B_{13})+e\bigl((\nu_1-13)K_{1,7}\bigr)
   		&=94+7(\nu_1-13) \nonumber\\
   		&=7\nu_1+3 \nonumber\\
   		&\ge e(H).
   	\end{align}
   Thus, the graph obtained has at least as many edges as $G$ yet more components isomorphic to \(B_{13}\) and \(K_{1,7}\), contrary to the choice of \(G\).
   	
   	   By now, we have shown that  every connected component of \(G\)  is isomorphic to
   	\(K_{1,7}\), \(B_7\), \(B_{10}\), or \(B_{13}\). Among these four graphs,  $B_{13}$ has the maximum number of edges. Thus,
   	the desired upper bound follows by choosing as many copies of \(B_{13}\) as possible
   	and then using the optimal remaining component according to the value \((s-1)\bmod 13\).
    	Let $\beta =(s-1)\bmod 13$.
    If $\beta \le6$, then $G$ is  isomorphic to $\lfloor \dfrac{s-1}{13} \rfloor B_{13}
   	+ \beta K_{1,7}$, we have
   \[
   \begin{aligned}
   e(G)
   &= \lfloor \dfrac{s-1}{13} \rfloor \times 94 +7 \times \beta\\
   &= 7 \times \{13 \times  \lfloor \dfrac{s-1}{13} \rfloor + \beta \}+3\lfloor \dfrac{s-1}{13} \rfloor\\
   &= 7 \times (s-1)+3\lfloor \dfrac{s-1}{13}\rfloor .
    \end{aligned}
   \]
   	 If $7 \le \beta \le 9$, then $G$ is  isomorphic to $\lfloor \dfrac{s-1}{13} \rfloor B_{13}+B_7 + ( \beta-7)K_{1,7}$.
   	 Therefore,
  	\[
   	\begin{aligned}
   		e(G)
   		&= \left\lfloor \dfrac{s-1}{13} \right\rfloor \times 94 + 50
   		+ 7 \times (\beta-7)\\
   		&= 7 \times \left\{13 \times \left\lfloor \dfrac{s-1}{13} \right\rfloor + \beta \right\}
   		+ 3\left\lfloor \dfrac{s-1}{13}\right\rfloor + 1\\
   		&= 7 \times (s-1)+3\left\lfloor \dfrac{s-1}{13}\right\rfloor + 1.
   	\end{aligned}
  	\]
   	If $10 \le \beta \le 12$, then $G$ is isomorphic to
   	$\left\lfloor \dfrac{s-1}{13} \right\rfloor B_{13}
   	+B_{10}+(\beta-10)K_{1,7}$.
   	Thus,
   \[
   \begin{aligned}
   	e(G)
   	&= \left\lfloor \dfrac{s-1}{13} \right\rfloor \times 94
   	+ 72 + 7 \times (\beta-10)\\
   	&= 7 \times \left\{
   	13 \times \left\lfloor \dfrac{s-1}{13} \right\rfloor +\beta
   	\right\}
   	+ 3\left\lfloor \dfrac{s-1}{13} \right\rfloor + 2\\
   	&= 7 \times (s-1)
   	+ 3\left\lfloor \dfrac{s-1}{13} \right\rfloor + 2.
   \end{aligned}
   \]
   	The key extremal graphs attain exactly the bound. This completes the proof.
 \end{proof}

Theorem~\ref{thm1} follows directly from Lemmas~\ref{lem3.2}, ~\ref{lem3.3} and ~\ref{lem3.4}  and
Theorems~\ref{thm3.1} and ~\ref{thm3.2}.\\

 \noindent \textbf{Data availability} No data was used for the research described in the article.
  
  \section*{Declarations}
   \noindent  \textbf{Conflict of interest} The authors declare that they have no known competing financial interests or personal
relationships that could have appeared to influence the work reported in this paper.



\end{document}